\documentclass[twoside,english]{elsarticle}
\usepackage[T1]{fontenc}
\usepackage[latin9]{inputenc}
\usepackage{colortbl}
\usepackage{float}
\usepackage{amsmath}
\usepackage{amssymb}
\usepackage{graphicx}
\usepackage{geometry}
\usepackage{wasysym}
\usepackage{esint}

\makeatletter

\providecommand{\tabularnewline}{\\}

\floatstyle{ruled}
\newfloat{algorithm}{tbp}{loa}
\providecommand{\algorithmname}{Algorithm}
\floatname{algorithm}{\protect\algorithmname}

\newenvironment{lyxlist}[1]
	{\begin{list}{}
		{\settowidth{\labelwidth}{#1}
		 \setlength{\leftmargin}{\labelwidth}
		 \addtolength{\leftmargin}{\labelsep}
		 }}
	{\end{list}}

\journal{Journal of Computational Physics}

\makeatother

\usepackage{babel}
\begin{document}
\begin{frontmatter}
\title{A fourth order MUSCL scheme based on polynomial reconstructions}
\author{Thomas Unfer}
\begin{abstract}
This paper introduces a fourth order MUSCL scheme for the compressible
Navier-Stokes equations. Fourth order accuracy is obtained in smooth
flow regions thanks to a novel face based polynomial reconstruction
procedure in the characteristic space. The multislope MUSCL method
is used as a backbone method near shock waves and contact discontinuities.
The polynomial reconstruction is interpreted as a MUSCL forward increment
and is compared to the backward increment from the multislope method
using a simple smoothness indicator function. This new smoothness
indicator, derived from an artificial viscosity switching function,
is used to accept or reject the polynomial reconstructions of any
order. If all polynomial reconstructions are rejected, the MUSCL reconstruction
is used. Thus the solution is made increasingly higher order when
moving away from discontinuities. 
\end{abstract}
\end{frontmatter}

\section{Introduction}

Originally introduced by Van Leer in 1979 \citep{key-20}, the MUSCL
method and its sequels are some of the most successful shock capturing
second order schemes in the finite difference and in the finite volume
approaches. However applying the method to unstructured meshes has
to be done with special care \citep{key-1,key-25}. The method was
extended to third order accuracy in smooth monotonic region thanks
to a dedicated limiter function by Koren \citep{key-21} but this
approach still smeared out extrema due to the TVD nature of the scheme.
Later, Cada and Torrilhon \citep{key-2} introduced a more advanced
third order limiter along with the concept of a confidence zone in
which the third order reconstruction can be used without applying
any slope limiting technique. Thus third order accuracy can be achieved
also in the vicinity of smooth extrema provided they are located within
the confidence zone. However a general procedure to determine such
a confidence zone was not given. Again, in the unstructured case,
third order accuracy can be easily lost if sufficient care is not
given \citep{key-26,key-27}. More recently, Jimenez-Garcia and Barakos
introduced a fourth order method for rotor flows \citep{key-28} exploiting
the more general successive differentiation technique of Yang et al.
\citep{key-29} to achieve a fourth order accuracy on unstructured
meshes with a MUSCL method. In this approach the numerical flux itself
remains second order accurate and the fourth order accuracy is obtained
by applying a higher order correction on the flux divergence operator
using a larger flux stencil. This paper aims at achieving fourth order
accuracy on the flux function itself by generalizing the approach
of Cada and Torrilhon using polynomial reconstructions. To determine
the confidence zone, a smoothness indicator function is used as in
\citep{key-18} but in a simplified form which is almost equivalent
to the switching function for artificial viscosity in the JST scheme
\citep{key-14}. The multislope MUSCL method of Le Touze et al. \citep{key-1}
for general unstructured meshes is used as a backbone second order
method. It is coupled with a new polynomial reconstruction much alike
the central least square reconstruction procedure used in ENO/WENO
schemes \citep{key-8,key-9,key-10,key-11,key-12} with one but major
difference. Rather than relying on a cell based reconstruction procedure,
a face based reconstruction procedure is derived. The other interest
of this method is to provide a potentially lighter alternative to
WENO schemes by bypassing the most computationally costly phase of
such schemes which is the weights computation \citep{key-23}. This
paper is organized as follows, Section 2 recalls the governing equations.
The numerical procedure is detailed in Section 3. Numerical validation
and classical problem results are presented in Section 4.

\section{Governing equations}

The goal of this paper is to numerically solve the compressible Navier-Stokes
equations in conservative form:

\begin{equation}
\frac{\partial U}{\partial t}+\vec{\nabla}\cdot\left(F_{c}\left(U\right)\right)=\vec{\nabla}\cdot\left(F_{d}\left(U\right)\right)\label{eq:NS equations}
\end{equation}

with the state vector $U=\left(\begin{array}{c}
\rho\\
\rho\vec{v}\\
\rho E
\end{array}\right)$ , the convective fluxes $F_{c}\left(U\right)=\left(\begin{array}{c}
\rho\vec{v}\\
\rho\vec{v}\otimes\vec{v}+pI\\
\left(\rho E+p\right)\vec{v}
\end{array}\right)$ and the viscous fluxes $F_{d}\left(U\right)=\left(\begin{array}{c}
0\\
\tau\\
\tau\cdot\vec{v}-q_{c}
\end{array}\right)$ 

$\rho$ is the density of the mixture. $\vec{v}$ is the velocity,
$p$ is the pressure given by the equation of state of an ideal gas
$p=\left(\gamma-1\right)\left(\rho E-\frac{\rho v^{2}}{2}\right)$
with $\gamma$ the specific heat ratio and $I$ the identity matrix.

$\tau$ is the viscous stress tensor: 
\begin{equation}
\tau=\mu\left(\nabla\overrightarrow{v}+\left(\nabla\overrightarrow{v}\right)^{T}-\frac{2}{3}\left(\nabla\cdot\overrightarrow{v}\right)I\right)\label{eq: viscous tensor}
\end{equation}
 with $\mu$ the dynamic viscosity. $q_{c}$ is the heat conduction:
$q_{c}=-\kappa\nabla T$ with $\kappa$ the heat conductivity and
$T$ the temperature. In case of an inviscid flow, the system reduces
to the Euler equations:

\begin{equation}
\frac{\partial U}{\partial t}+\vec{\nabla}\cdot F_{c}\left(U\right)=0\label{eq: Euler equations}
\end{equation}

with the state vector $U=\left(\begin{array}{c}
\rho\\
\rho\vec{v}\\
\rho E
\end{array}\right)$ and the convective fluxes $F_{c}\left(U\right)=\left(\begin{array}{c}
\rho\vec{v}\\
\rho\vec{v}\otimes\vec{v}+pI\\
\left(\rho E+p\right)\vec{v}
\end{array}\right)$ 

\section{Numerical procedure}

The numerical procedure described in this paper is based on the finite
volume method.

Let $\Omega$ be a polygonal domain in $\mathbb{R}^{D}$ ($D=1,2,3$).
Let $M=\left\{ K_{i},i=1,...,N\right\} $ be a possibly unstructured
partition of the domain $\Omega$ in N cells $K_{i}$. Applying the
finite volume method to the system of equations \eqref{eq:NS equations}
leads to the following semi-discrete system:

\begin{equation}
\frac{\partial U_{i}}{\partial t}\left(t\right)=\frac{1}{\mathcal{V}_{i}}\intop_{K_{i}}U\left(x,t\right)dx=-\frac{1}{\mathcal{V}_{i}}\sum_{j}\widetilde{F}\left(U\right)\cdot\Gamma_{K_{i}\cap K_{j}}n_{K_{i}\cap K_{j}}\label{eq: Finite Volumes Conservation law}
\end{equation}

where $\mathcal{V}_{i}$ is the volume of the cell $K_{i}$ and $n_{K_{i}\cap K_{j}}$
is the normal vector of the face of surface $\Gamma_{K_{i}\cap K_{j}}$
between cell $K_{i}$ and its neighbor $K_{j}$ . $\widetilde{F}\left(U\right)$
is the average of the numerical fluxes evaluated at the first Gauss
points for fourth order accuracy. For second order accuracy, evaluating
$\widetilde{F}\left(U\right)$ at the face centroid is sufficient.
For better robustness a local characteristic decomposition is used
based on Roe-averaged states at each face \citep{key-7}. The formulation
of Rohde \citep{key-16} is used to compute the wave decomposition.

\subsection{A polynomial wave reconstruction in the face basis}

The reconstruction operator used in this work is very similar to those
used in WENO schemes over unstructured meshes (see for instance \citep{key-10,key-11,key-12}).
However there is one important difference. In \citep{key-11,key-12}
a different mapping is used for each cell. The reference frame is
transformed into a basis associated with one of the tetrahedra arising
from the decomposition of the cell in elements of such type. Let the
four vertices of this tetrahedron be: $w^{'}_{1}=\left(x_{1},y_{1},z_{1}\right)$,
$w^{'}_{2}=\left(x_{2},y_{2},z_{2}\right)$ $w^{'}_{3}=\left(x_{3},y_{3},z_{3}\right)$
and $w^{'}_{4}=\left(x_{4},y_{4},z_{4}\right)$. The classical mapping
is the following:
\begin{equation}
\left(\begin{array}{c}
x\\
y\\
z
\end{array}\right)=\left(\begin{array}{c}
x_{1}\\
y_{1}\\
z_{1}
\end{array}\right)+\left(\begin{array}{ccc}
x_{2}-x_{1} & x_{3}-x_{1} & x_{4}-x_{1}\\
y_{2}-y_{1} & y_{3}-y_{1} & y_{4}-y_{1}\\
z_{2}-z_{1} & z_{3}-z_{1} & z_{4}-z_{1}
\end{array}\right)\left(\begin{array}{c}
\xi\\
\eta\\
\zeta
\end{array}\right)\label{eq: weno mapping}
\end{equation}

\begin{figure}[H]
\centering\includegraphics[scale=0.8]{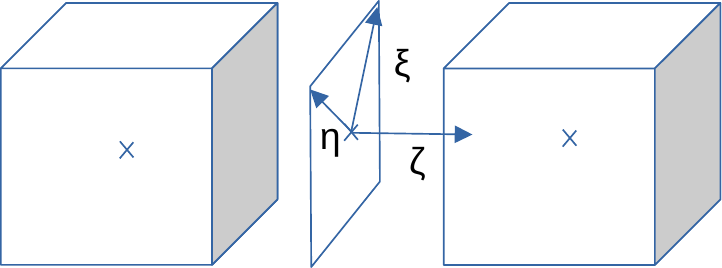}

\caption{\label{fig:Sketch-of-the}Sketch of the mapping for a 3D Cartesian
grid}

\end{figure}

The purpose of such mapping is to transform each cell into a reference
unit element. When later imposing some conservation constraint on
the polynomial reconstruction, the effect of the Jacobian determinant
of the mapping cancels out (See \citep{key-11}). This cancellation
insures that the reconstruction matrices do not become ill-conditioned
when the mesh is distorted. In the present work, a reconstruction
operator is defined for each face in the basis $\left(b{{}^1},b{{}^2},n\right)$.
Let $C_{g}=\left(x_{Cg},y_{Cg},z_{Cg}\right)$ be the face centroid,
$b{{}^1}$ a unit vector directed from $C_{g}$ to an arbitrary face
vertex $w_{0}$, $b{{}^2}$ taken in the face and normal to $b{{}^1}$
and $n$ being the face direct normal to $\left(b{{}^1},b{{}^2}\right)$.
Let $C^{L}_{g}=\left(x^{L}_{Cg},y^{L}_{Cg},z^{L}_{Cg}\right)$ be
the left cell centroid, $C^{R}_{g}=\left(x^{R}_{Cg},y^{R}_{Cg},z^{R}_{Cg}\right)$
be the right cell centroid. Left and right cells are defined so that
the normal $n$ is oriented from the left cell to the right cell.
A sketch of the transform is presented on Figure \ref{fig:Sketch-of-the}.

The mapping considered in this paper is the following:
\begin{equation}
\left(\begin{array}{c}
x\\
y\\
z
\end{array}\right)=\left(\begin{array}{c}
x_{Cg}\\
y_{Cg}\\
z_{Cg}
\end{array}\right)+J\left(\begin{array}{c}
\xi\\
\eta\\
\zeta
\end{array}\right)\label{eq:M4 mapping}
\end{equation}

with
\begin{equation}
J=\left(\begin{array}{ccc}
\left\Vert w_{0}-C_{g}\right\Vert x_{b1} & \left\Vert w_{0}-C_{g}\right\Vert y_{b1} & \left\Vert w_{0}-C_{g}\right\Vert z_{b1}\\
max_{j}\left|\left(w_{j}-C_{g}\right).b{{}^2}\right|x_{b2} & max_{j}\left|\left(w_{j}-C_{g}\right).b{{}^2}\right|y_{b2} & max_{j}\left|\left(w_{j}-C_{g}\right).b{{}^2}\right|z_{b2}\\
\frac{\left\Vert C^{L}_{g}-C_{g}\right\Vert +\left\Vert C^{R}_{g}-C_{g}\right\Vert }{2}x_{n} & \frac{\left\Vert C^{L}_{g}-C_{g}\right\Vert +\left\Vert C^{R}_{g}-C_{g}\right\Vert }{2}y_{n} & \frac{\left\Vert C^{L}_{g}-C_{g}\right\Vert +\left\Vert C^{R}_{g}-C_{g}\right\Vert }{2}z_{n}
\end{array}\right)\label{eq: M4 mapping matrix}
\end{equation}

$w_{j}$ being the face vertices. For a Cartesian mesh, this mapping
transforms a face into an unit face and the distance between the cells
centroids becomes unity. For unstructured meshes with reasonable distortion,
as for the test cases presented in this paper, the transformed coordinates
norm $\sqrt{\xi{{}^2}+\eta{{}^2}+\zeta{{}^2}}$ remains of the order
of one and the scaling effects are canceled as with the original mapping.
However the behavior of this mapping under extreme mesh distortion
has not been investigated.

\subsubsection{A low dissipation face centered polynomial reconstruction (M3, M4
schemes)}

Let consider a conservative variable $u\left(x,y,z\right)$ with a
space average value $\bar{u_{0}}$ over volume $V_{s}$. Apart from
the mapping, the new reconstruction procedure closely follows \citep{key-12}.
Reusing the same notations for simplicity, let the polynomial reconstruction
for each cell s=L,R be:
\begin{equation}
p\left(\xi,\eta,\zeta\right)=\bar{u_{0}}+\sum^{M}_{k=1}a_{k}\varPhi_{k}\left(\xi,\eta,\zeta\right)\label{eq: polynomial reconstruction}
\end{equation}

$M$ is equal to 9 in 2D (respectively 19 in 3D) for a fourth order
reconstruction.

One important feature that has to be imposed to any polynomial reconstruction
for finite volume methods is the conservation property i.e.:

\begin{equation}
\frac{1}{V_{s}}\int_{V_{s}}p\left(\xi,\eta,\zeta\right)d\xi d\eta d\zeta=\bar{u_{0}}\label{eq: conservative polynom}
\end{equation}

In \citep{key-11} this condition is enforced using some Lagrange
multiplier, in \citep{key-12} the condition is enforced by reducing
the search space, considering only linear combinations of base functions
that are themselves conservatives. The latter approach is followed
in this work. Legendre polynomials $\varPsi_{k}\left(\xi,\eta,\zeta\right)$
are used as base functions. The averaged value of the base functions
over the considered cell (respectively left or right) is subtracted
from the base functions to define a conservative base $\varPhi_{ks}\left(\xi,\eta,\zeta\right)$. 

\begin{equation}
\varPhi_{ks}\left(\xi,\eta,\zeta\right)=\varPsi_{k}\left(\xi,\eta,\zeta\right)-\frac{1}{V_{s}}\int_{V_{s}}\varPsi_{k}d\xi d\eta d\zeta\label{eq: polynom base function}
\end{equation}

For each cell $m$ in the stencil, for each side $s$ and for each
polynomial $k$, the following integrals are evaluated during the
initial setup phase of the calculation:

\begin{equation}
A_{mks}=\frac{1}{V_{m}}\int_{V_{m}}\varPhi_{ks}d\xi d\eta d\zeta\label{eq: reconstruction matrix coefficients}
\end{equation}

This gives rise to the following over determined linear system, which
is solved in a least square sense using some QR factorization: 

\begin{equation}
\sum^{M}_{k=1}A_{mks}a_{ks}=\left(\bar{u_{m}}-\bar{u_{s}}\right)\label{eq: reconstruction system}
\end{equation}

Both sides, left and right, share the same system. The line corresponding
to the cell $s$ is actually zeroed out on each side respectively.
But with an appropriate cell stencil selection (See \ref{subsec:Stencil-selection-algorithm})
the system remains over determined and can be resolved. A third order
centered scheme (M3 scheme) is defined by solving for a tensorized
polynomial basis up to order 2. A fourth order centered scheme (M4
scheme) is defined by solving for a tensorized polynomial basis up
to order 3. Both M3 and M4 schemes can be used standalone to simulate
flows that do not exhibit any shock wave or contact discontinuity.
An important feature of this discretization is that both sides only
differ by one line (one cell) in the least square problem. This means
that when the polynomial order is increased, the relative weight of
the stencil difference in the reconstruction tends to diminish faster
in this approach than in a cell centered reconstruction.

Note: defining a single fully centered discretization by subtracting
the average value of both cells to the base polynomials:

\begin{equation}
\varPhi_{ks}\left(\xi,\eta,\zeta\right)=\varPsi_{k}\left(\xi,\eta,\zeta\right)-\frac{1}{V_{L}+V_{R}}\int_{K_{L}\cup K_{R}}\varPsi_{k}d\xi d\eta d\zeta\label{eq: centered reconstruction}
\end{equation}

actually leads to a unstable scheme even on smooth solutions, so keeping
a certain amount of directional information in the reconstruction
is crucial.

\subsubsection{\label{subsec:Stencil-selection-algorithm}Stencil selection algorithm
for the polynomial reconstruction}

The reconstruction stencil is built by recursively adding more cells
using direct face/cell neighbors from the considered face starting
with left and right cells. Other choices are of course possible (See
for example \citep{key-13}) but were not investigated in the present
work. The target number of cells is chosen such as having a least
$2M$ cells into the stencil. An additional requirement on the condition
number $\kappa\left(R\right)$ of matrix $R$ being larger than $10^{-5}$
is also imposed using the following algorithm:

\begin{algorithm}[H]
\caption{Stencil selection for the polynomial reconstruction at face1}

$search\_depth=1$

$N_{cell}=0$

while $N_{cell}<2M$ or $\kappa\left(R\right)<10{{}^-}{{}^5}$

\hspace{2em}$N_{cell}=add\_new\_cells\_at\_depth\left(face1,search\_depth\right)$

\hspace{2em}compute the added $A_{mks}$ integrals

\hspace{2em}compute QR factorization

\hspace{2em}compute new $\kappa\left(R\right)$

\hspace{2em}$search\_depth=search\_depth+1$
\end{algorithm}

Note: this algorithm insures a symmetric stencil generation which
is essential to keep symmetric solution for symmetric problems (See
\ref{subsec:2D-Riemann-problem})

\begin{figure}[H]
\begin{minipage}[t]{0.45\textwidth}%
\includegraphics[width=0.8\textwidth]{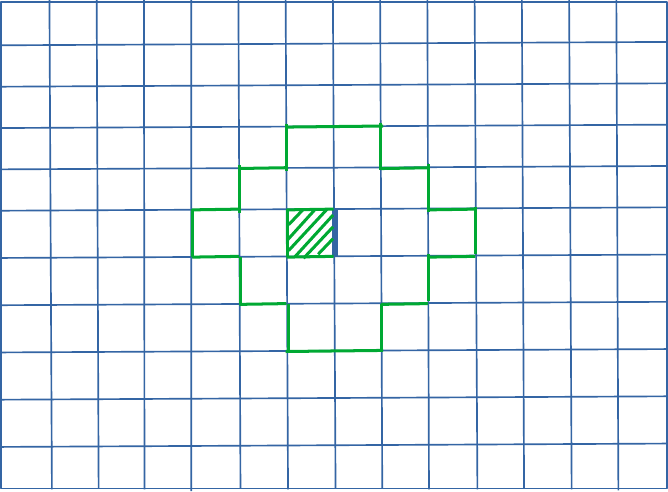}%
\end{minipage}\hfill{}%
\begin{minipage}[t]{0.45\textwidth}%
\includegraphics[width=0.8\textwidth]{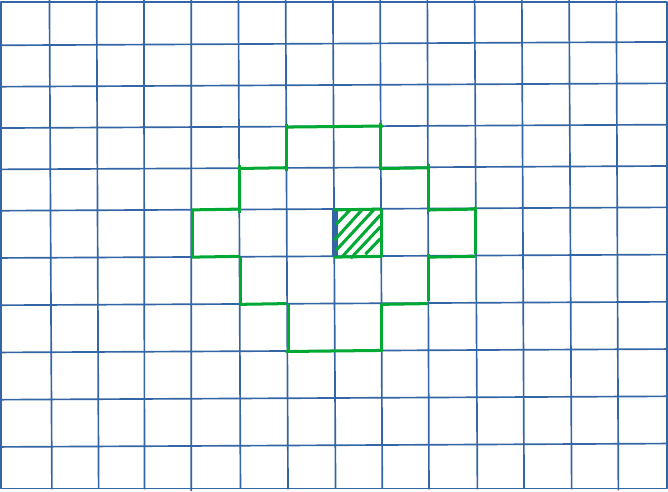}%
\end{minipage}

\caption{\label{fig:Stencil-for-left}Stencil for left cell (green on left)
and right cell (green on right) of a vertical face (bold blue) on
a 2D Cartesian grid}

\end{figure}

Figure \ref{fig:Stencil-for-left} shows an example of stencil used
for fourth order reconstruction on a 2D Cartesian grid.

\subsubsection{Multislope second order MUSCL reconstruction (M2 scheme)}

\begin{figure}[H]
\begin{centering}
\includegraphics{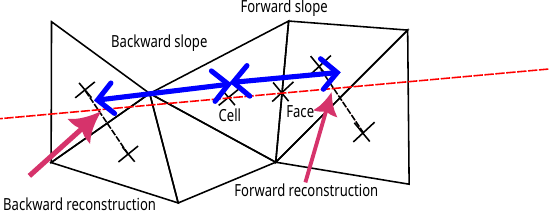}
\par\end{centering}
\caption{\label{fig: multislope MUSCL}Slopes definition for the multislope
MUSCL method in 2D}
\end{figure}

The scheme that is intended to be used in the vicinity of shocks and
contact discontinuities is the multislope MUSCL method of Le Touze
et al \citep{key-1}. It has been selected for its ability to be second
order accurate over unstructured meshes when the solution is smooth.
The wave reconstruction at the face centroids (see Figure \ref{fig: multislope MUSCL})
is done with the van Albada limiter\citep{key-3}:
\begin{equation}
\Theta_{VA}\left(a,b\right)=\frac{\left(a{{}^2}+\epsilon\right)b+\left(b{{}^2}+\epsilon\right)a}{a{{}^2}+b{{}^2}+\epsilon}\label{eq: Van Albada limiter}
\end{equation}
$\epsilon$ is a small numerical value set to $10{{}^-}{{}^1}{{}^0}{{}^0}$
in practice. $a$ and $b$ are the increments from the cell values
to the reconstructed values which are proportional to the actual slopes
and can be equivalently limited. The principle of the method is to
reconstruct the wave values along the direction from cell to face.
To do so, two cells are selected in 2D (respectively three in 3D)
based on geometrical criteria following \citep{key-1}. The forward
and backward values are determined as a convex combination of a selected
cell pair values (respectively triplet values) corresponding to the
barycentric coordinates of the intersection of the line going from
one cell centroid to the other with the reconstruction direction.
(respectively intersection with the plan formed by the triplet and
the reconstruction direction in 3D). When using the stencil selection
algorithm from Section \ref{subsec:Stencil-selection-algorithm},
the cell pairs or triplets needed for the multislope method are always
part of the polynomial reconstruction stencil. 

\subsection{A Fourth order MUSCL Scheme (M432 scheme)}

\subsubsection{A new smoothness indicator function}

In the JST scheme, Jameson et al introduced a pressure based artificial
viscosity switching function which has the following form in the x
direction on a 2D Cartesian grid (See \citep{key-14}):

\begin{equation}
\nu_{i,j}=\frac{\left|p_{i+1,j}-2p_{i,j}+p_{i-1,j}\right|}{\left|p_{i+1,j}\right|+2\left|p_{i,j}\right|+\left|p_{i-1,j}\right|}\label{eq: Jameson sensor}
\end{equation}

Inspired by this, let the smoothness indicator function $\Omega^{l}_{s}$
for variable $X$ at Gauss point $l$ from side $s$ be:

\begin{equation}
\Omega^{l}_{s}\left(\Delta X^{s}_{F}\left(l\right),\Delta X^{s}_{B},X^{s}\right)=\frac{\left|\Delta X^{s}_{F}\left(l\right)-\Delta X^{s}_{B}\right|}{\left|\Delta X^{s}_{F}\left(l\right)-\Delta X^{s}_{B}+4X^{s}\right|+\epsilon_{X_{i}}}\label{eq: smoothness indicator function}
\end{equation}

$\Delta X^{s}_{F}\left(l\right)$ is a forward increment and is computed
from the polynomial reconstruction from side $s$ at the $l^{th}$
Gauss point of the face: 
\begin{equation}
\Delta X^{s}_{F}\left(l\right)=\sum^{M}_{k=1}a_{ks}\varPhi_{k}\left(\xi^{Gauss}_{l},\eta^{Gauss}_{l},0\right)\label{eq: forward slope from reconstruction}
\end{equation}

$\epsilon_{X_{i}}$ is a small numerical value taken in practice equal
to $10^{-12}$ times $max_{i}\left(X^{L,R}_{i}\right)$. The purpose
of this small number is to always keep the indicator function definite
but also to prevent the switching to the second order scheme when
some waves are very close to zero and thus very noisy. Typical examples
are shear waves in the smooth test case, see Section \ref{subsec:Smooth-test-case}.
$\Delta X^{s}_{B}$ is the backward increment from side $s$ and is
computed from the MUSCL multislope method. The smoothness indicator
function is used to switch from one polynomial reconstruction to a
lower order down to the second order MUSCL reconstruction when the
solution is not smooth enough for a particular wave. The activation
thresholds of the MUSCL reconstruction depends on the maximum local
Mach number computed for each cell, left and right, and have been
numerically adjusted for a wide range of situations:

\begin{equation}
\scorpio_{max}=max\left(\frac{\left\Vert \vec{v}_{s}\right\Vert }{\sqrt{\gamma RT_{s}}}\right)\label{eq: Riemann solver mach}
\end{equation}
 with $s=L,R$

\begin{equation}
\widetilde{\scorpio_{max}}=min\left(5.0\times max\left(0.0,\scorpio_{max}-0.4\right),1.0\right)\label{eq: indicator smoothness mach}
\end{equation}

\subsubsection{Algorithm of the M432 scheme}

\begin{algorithm}[H]
\caption{Pseudo code for the numerical flux computation in M432 scheme}

For each face in mesh

\hspace{2em}Compute local Mach number $\widetilde{\scorpio_{max}}$

\hspace{2em}Compute average Roe state

\hspace{2em}Get conservatives variables for all cells in the stencil

\hspace{2em}Apply boundary conditions for ghost cells if any

\hspace{2em}Compute characteristic space transform matrices

\hspace{2em}Compute left and right wave amplitudes

\hspace{2em}Compute maximum wave amplitude $max_{i}\left(X^{L,R}_{i}\right)$
and $\epsilon_{X_{i}}$ 

\hspace{2em}Compute wave amplitudes for the other cells in the stencil

\hspace{2em}For each wave in the system

\hspace{4em}Compute forward and backward MUSCL reconstruction

\hspace{4em}For each Gauss point in the face

\hspace{6em}Compute M4 polynomial reconstruction at the Gauss point

\hspace{6em}Compute smoothness indicator $\Omega^{l}_{s}\left(\Delta X^{s}_{F}\left(l\right),\Delta X^{s}_{B},X^{s}\right)$
for $s=L,R$

\hspace{6em}If $\Omega^{l}_{s}\left(\Delta X^{s}_{F}\left(l\right),\Delta X^{s}_{B},X^{s}\right)<Threshold$
for $s=L$ and $s=R$ 

\hspace{8em}use M4 at the Gauss point

\hspace{6em}Else

\hspace{8em}Compute M3 polynomial reconstruction at the Gauss point

\hspace{8em}Compute smoothness indicator $\Omega^{l}_{s}\left(\Delta X^{s}_{F}\left(l\right),\Delta X^{s}_{B},X^{s}\right)$
for $s=L,R$ with M3

\hspace{8em}If $\Omega^{l}_{s}\left(\Delta X^{s}_{F}\left(l\right),\Delta X^{s}_{B},X^{s}\right)<Threshold$
for $s=L$ and $s=R$ 

\hspace{10em}use M3 at the Gauss point

\hspace{8em}Else 

\hspace{10em}use multislope MUSCL M2 wave reconstruction at the Gauss
point

\hspace{2em}For each Gauss point in the face

\hspace{4em}Compute left and right reconstructed states from reconstructed
wave amplitudes

\hspace{4em}Compute reconstructed primitive variables

\hspace{4em}Compute numerical flux at Gauss point using Riemann solver

\hspace{2em}Compute average numerical flux through face
\end{algorithm}

\subsection{Numerical tuning of the smoothness thresholds}

Analyzing the switching function of the JST scheme (equation \ref{eq: Jameson sensor}),
it can be seen as a relative acoustic pressure sensor measuring $\frac{p'}{p_{0}}$
for the shortest possible wave length in the mesh. It is well known
that the transition between linear and non linear acoustics occurs
between $\frac{p'}{p_{0}}\simeq10{{}^-}{{}^2}$ and $\frac{p'}{p_{0}}\simeq10{{}^-}{{}^3}$.
This physical reasoning gives a rough estimate of the admissible thresholds
for the smoothness indicator. The numerical procedure used for the
final tuning is the following: some classical test case suite is considered
consisting of the Shu-Osher test case (Section \ref{subsec:Shu-Osher-test-case}),
a Smooth test case (Section \ref{subsec:Smooth-test-case}), a Mach
20 bow shock (Section \ref{subsec:Mach-20-bow}), a 2D Riemann problem
(Section \ref{subsec:2D-Riemann-problem}) and others cases non presented
in this paper: periodic vortex convection, double Mach reflection,
Mach 3 wind tunnel with a step, single mode Rayleigh Taylor instability.
The Mach 20 bow shock test case acts as a kind of stability stress
test and can be use to determine a single constant value for all waves:
$2.10{{}^-}{{}^3}$. Then the contact wave threshold can be relaxed
keeping stability for the Mach 20 case and insuring that the single
mode Rayleigh Taylor instability does not create density overshoots.
The shear waves do not tend to generate any instability or wiggles
especially if Mach number is low, that's why the threshold can be
relaxed depending on the local Mach number $\widetilde{\scorpio_{max}}$.
This feature maximize the use of the fourth order scheme in the vicinity
of vortices. The final tuning is as follows:

If $X$ is an acoustic wave, the switching is triggered when: 
\begin{equation}
\Omega^{l}_{s}\left(\Delta X^{s}_{F}\left(l\right),\Delta X^{s}_{B},X^{s}\right)>2.10^{-3}\label{eq: sensor activation pressure wave}
\end{equation}

If $X$ is a contact wave, the switching is triggered when: 
\begin{equation}
\Omega^{l}_{s}\left(\Delta X^{s}_{F}\left(l\right),\Delta X^{s}_{B},X^{s}\right)>2.10^{-2}\label{eq: sensor activation contact wave}
\end{equation}

If $X$ is a shear wave, the switching is triggered when: 
\begin{equation}
\Omega^{l}_{s}\left(\Delta X^{s}_{F}\left(l\right),\Delta X^{s}_{B},X^{s}\right)>2.10^{-2}\widetilde{\scorpio_{max}}+10^{3}\left(1.0-\widetilde{\scorpio_{max}}\right)\label{eq: sensor activation shear wave}
\end{equation}
The proposed tuning is intended to be general and has been numerically
tuned to give a reasonably non oscillatory behavior of the scheme.
Using M432 scheme makes the approximation order increasingly higher
moving away from discontinuities analogously to what has been done
for WENO schemes by Balsara et al. in \citep{key-23}.

\subsection{Convergence of the M432 scheme}

The convergence of the M432 scheme can be deduced from the properties
of the underlying schemes. Equipped with the smoothness indicator,
M432 scheme switches to M2 scheme in the vicinity of non smooth region.
Therefore the maximum principle derived in \citep{key-1} holds and
give non linear stability of the scheme under the standard CFL condition
for MUSCL schemes:

\begin{equation}
\Delta t<0.5\times min_{i}\left(\frac{\left|\mathcal{V}_{i}\right|}{\left(max\left(\left\Vert \mathbf{v}_{j}\right\Vert ,\left\Vert \mathbf{v}_{i}\right\Vert \right)+max\left(c_{j},c_{i}\right)\right)\sum_{j}\Gamma_{K_{i}\cap K_{j}}}\right)\label{eq:dt CFL}
\end{equation}

In practice a CFL number of 0.4 is used in all the numerical results
presented in this paper. For viscous flows an additional constraint
based on Fourier number is imposed:

\begin{equation}
\Delta t<0.1\times min_{i}\left(\frac{\left|\mathcal{V}_{i}\right|^{2}}{2\frac{\mu_{i}}{\rho_{i}}\left(\sum_{j}\Gamma_{K_{i}\cap K_{j}}\right)^{2}}\right)\label{eq: dt Fourier}
\end{equation}

For smooth flows, having linear stability of the M4 scheme is sufficient.
The numerical flux for M4 has the following form:

\begin{equation}
F\left(\bar{u_{L}}+\sum^{M}_{k=1}a_{k}\varPhi^{L}_{k}\left(\xi,\eta,\zeta\right),\bar{u_{R}}+\sum^{M}_{k=1}b_{k}\varPhi^{R}_{k}\left(\xi,\eta,\zeta\right)\right)=F\left(u\right)+O\left(\Delta x{{}^4}\right)\label{eq:Fourth order flux}
\end{equation}

This numerical flux function is equivalent to the one used with the
central stencil of an ENO or WENO scheme, therefore general results
or ENO/WENO schemes on unstructured meshes apply. Provided that the
mesh is regular enough and that the numerical flux function is monotonic,
which is the case for a Riemann solver, it insures the linear stability
under the same CFL condition and the fourth order accuracy of M4. 

\subsection{Novelty of the proposed approach}

The proposed approach combines several algorithms from the literature
with some original contributions: the smoothness indicator function
for the characteristic waves is novel and the mapping and stencil
selection as well. Also the idea of hybridizing a MUSCL scheme with
some centered polynomial reconstruction is new.

\subsection{Computation cost comparison with WENO type schemes}

Given that the M4 scheme has some direct connection with WENO schemes,
it is natural to compare the relative computational costs. In case
of WENO there is one QR reconstruction for the central reconstruction
and one QR reconstruction per each directional polynomial stencil
(at least 6 for a hexahedron) and 7 non linear weights computation.
According to \citep{key-23}, for a large number of numerical experiments,
the reconstruction plus the weight computation phase last more than
two third of the computational time. On the opposite, the M432 scheme
has only one QR reconstruction at fourth order plus one cheaper QR
reconstruction at third order and only two MUSCL slope computation
per face. A direct comparison with WENO was not done in this study
and there is no claim at this point that M432 performs as well as
WENO in the transition between smooth and non linear flow regions.
However the proposed algorithm is clearly simpler, that's why M432
scheme can be seen as a potentially lighter alternative to WENO. This
question has to be addressed in a future work.

\subsection{Gradient reconstruction and boundary conditions}

The gradient reconstruction at the Gauss points is done using the
average of the $4^{th}$ order polynomial gradients from both sides.
It is also a common practice for WENO schemes (see \citep{key-12,key-13}):

\begin{equation}
\left(\begin{array}{c}
\frac{\partial u}{\partial x}\\
\frac{\partial u}{\partial y}\\
\frac{\partial u}{\partial z}
\end{array}\right)=\frac{1}{2}\left(J{{}^-}{{}^1}\right)^{T}\left(\left(\begin{array}{c}
\frac{\partial p}{\partial\xi}\\
\frac{\partial p}{\partial\eta}\\
\frac{\partial p}{\partial\zeta}
\end{array}\right)_{L}+\left(\begin{array}{c}
\frac{\partial p}{\partial\xi}\\
\frac{\partial p}{\partial\eta}\\
\frac{\partial p}{\partial\zeta}
\end{array}\right)_{R}\right)+\frac{4}{3\left\Vert C^{R}_{g}-C^{L}_{g}\right\Vert }\left(U_{R}-U_{L}\right)n_{K_{R}\cap K_{L}}\label{eq: gradient from polynomial}
\end{equation}

The second term in equation (\ref{eq: gradient from polynomial})
is the penalty term of Gassner et al. \citep{key-15}, it helps suppressing
odd-even coupling modes as already stated in \citep{key-13}.

For the boundary conditions, the stencil is simply extended with ghost
cells and the boundary treatments are applied to the ghost cell values. 

Note: for simplicity, the ghost cell values are just straightforwardly
deduced from the normal direction of the considered boundaries. This
treatment is making the method genuinely second order accurate in
the vicinity of curved boundaries, which is the case in the numerical
examples showed in sections \ref{subsec:Mach-20-bow}, \ref{subsec:Low-Mach-channel}
and \ref{subsec:Cylinder-wake}. To recover a full third or fourth
order accuracy without resorting to curved control volumes, a more
complex treatment such as Inverse Lax Wendroff procedure \citep{key-33},
Shifted Boundary Method \citep{key-34} or Reconstruction of Off-side
Data \citep{key-43} could be applied. In any case, the implementation
would follow closely the same procedure as for WENO schemes.

\subsection{Riemann solver}

When the local Mach number is greater than $0.3$, the numerical fluxes
are computed using the approximate Riemann solver HLLC-ADC of Simon
et al \citep{key-4} which is an hybridization of the original HLLC
solver \citep{key-5} and the HLLE solver \citep{key-6} to mitigate
numerical shock instabilities.

\begin{equation}
F_{HLLE/HLLC}=\left\{ \begin{array}{c}
F_{HLL}+\omega S_{L}\left(U^{HLLC}_{*L}-U^{HLL}_{*}\right)\qquad if\;S_{L}\leq0\leq S_{M}\\
F_{HLL}+\omega S_{R}\left(U^{HLLC}_{*R}-U^{HLL}_{*}\right)\qquad if\;S_{M}\leq0\leq S_{R}
\end{array}\right\} \label{eq: Riemann solver switch}
\end{equation}

with the switching function $\omega$ defined for a Cartesian grid
in \citep{key-4} as $\omega=min_{k}\left(f_{k}\right)$ with $f_{k}=min\left(\frac{p_{R}}{p_{L}},\frac{p_{L}}{p_{R}}\right)^{3}$,
$k$ being the faces sharing a node with the considered face. In the
context of this paper this function has been replaced by:

$\widetilde{\omega}=min_{j}\left(\widetilde{f_{j}}\right)$ with $\widetilde{f_{j}}=\left(\frac{min\left(p_{j}\right)}{max\left(p_{j}\right)+\epsilon}\right)^{3}$,
$p_{j}$ being the pressure estimated at each face vertex using the
reconstructed pressure gradient computed for each Gauss point: 
\begin{equation}
p_{j}=\frac{p_{L}+p_{R}}{2}+\overrightarrow{\nabla p}\cdot\left(X_{j}-X_{C_{G}}\right)\label{eq: pressure at vertex from gradient}
\end{equation}

For local Mach number lower than 0.3, the original HLLC solver is
used with the low Mach correction of Dellacherie et al \citep{key-17}.
$p^{*}$, the pressure used for HLLC scheme in the star region, is
replaced by $\widetilde{p^{*}}$:

\begin{equation}
\widetilde{\scorpio^{R}_{max}}=min\left(3*\scorpio_{max},1\right)\label{eq: mach for low mach correction}
\end{equation}

\begin{equation}
\widetilde{p^{*}}=\widetilde{\scorpio^{R}_{max}}p^{*}+\left(1-\widetilde{\scorpio^{R}_{max}}\right)\frac{p_{L}+p_{R}}{2}\label{eq: pressure for low mach correction}
\end{equation}

\subsection{Time integration procedure}

The solution is advanced in time using a RK4 (3/8 Rule) procedure:

\begin{equation}
U_{i}\left(t+\Delta t\right)=U_{i}\left(t\right)+\frac{\Delta t}{8}\left(k_{1}+3k_{2}+3k_{3}+k_{4}\right)\label{eq: RK4 3/8}
\end{equation}
with:

\begin{equation}
k_{1}=-\vec{\nabla}\cdot\left(\widetilde{F}\left(U_{i}\left(t\right)\right)\right)\label{eq: RK4 slope1}
\end{equation}

\begin{equation}
k_{2}=-\vec{\nabla}\cdot\left(\widetilde{F}\left(\left(U_{i}\left(t\right)+\frac{\Delta t}{3}k_{1}\right)\left(t+\frac{\Delta t}{3}\right)\right)\right)\label{eq: RK4 slope2}
\end{equation}

\begin{equation}
k_{3}=-\vec{\nabla}\cdot\left(\widetilde{F}\left(\left(U_{i}\left(t\right)-\frac{\Delta t}{3}k_{1}+\Delta tk_{2}\right)\left(t+\frac{2\Delta t}{3}\right)\right)\right)\label{eq: RK4 slope3}
\end{equation}

\begin{equation}
k_{4}=-\vec{\nabla}\cdot\left(\widetilde{F}\left(\left(U_{i}\left(t\right)+\Delta tk_{1}-\Delta tk_{2}+\Delta tk_{3}\right)\left(t+\Delta t\right)\right)\right)\label{eq: RK4 slope4}
\end{equation}

and $\widetilde{F}=F_{c}-F_{d}$

\section{Numerical results}

\subsection{\label{subsec:Shu-Osher-test-case}Shu-Osher test case}

This test case simulates a normal shock moving inside a region with
density fluctuations, the initial conditions are:

\begin{equation}
\left(\begin{array}{c}
\rho_{L}\\
p_{L}\\
v_{L}
\end{array}\right)=\left(\begin{array}{c}
3.857143\\
10.3333\\
2.62939
\end{array}\right),\left(\begin{array}{c}
\rho_{R}\\
p_{R}\\
v_{R}
\end{array}\right)=\left(\begin{array}{c}
1+0.2sin\left(5x\right)\\
1\\
0
\end{array}\right)\label{eq: Shu-Osher test case}
\end{equation}

\begin{figure}[H]
\begin{centering}
\includegraphics[scale=0.3]{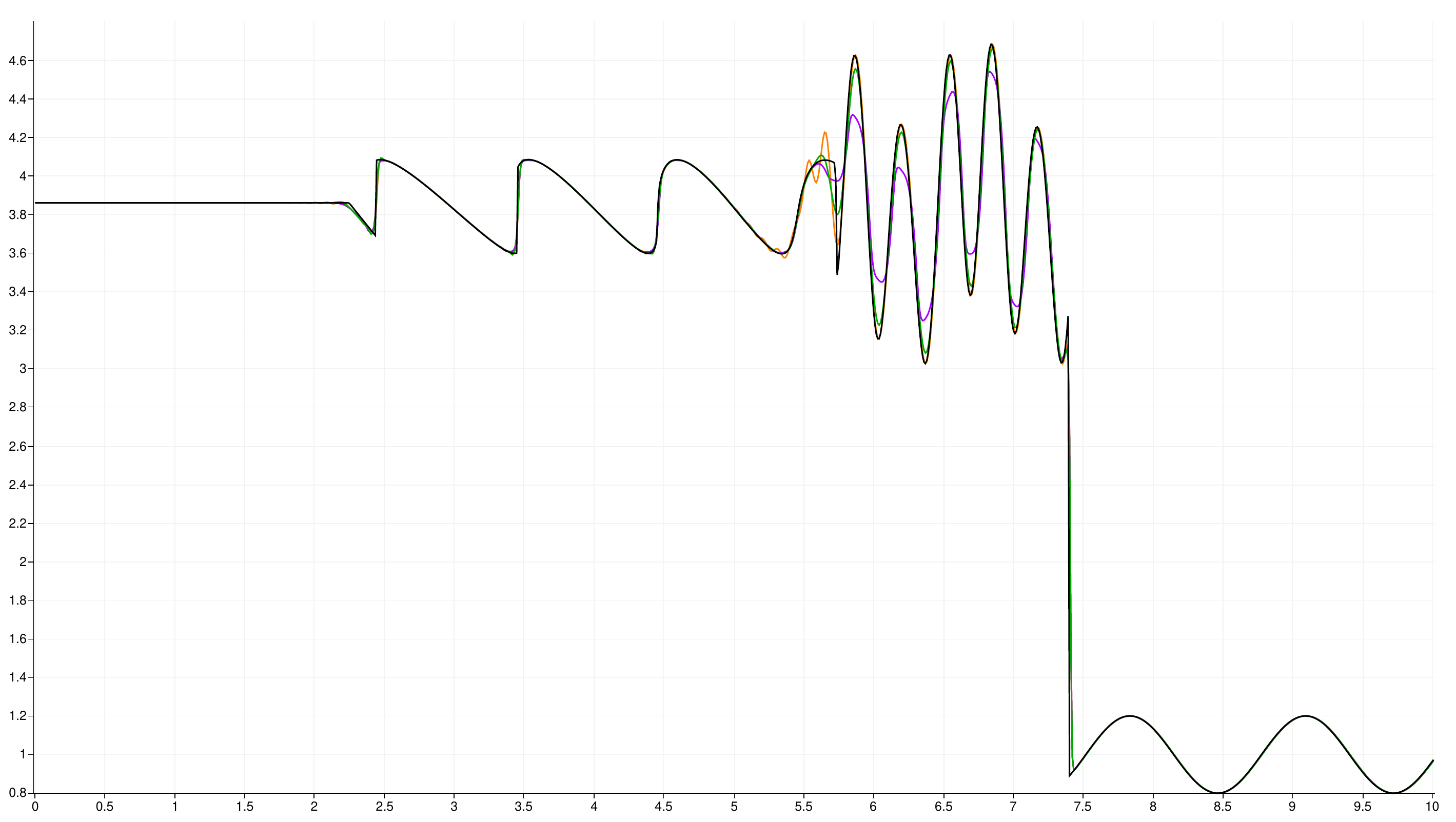}
\par\end{centering}
\caption{\label{fig:Density Shu Osher}Density profiles for the Shu-Osher test
case for M432 (orange), M32 (green) and M2 (violet) schemes vs reference
solution (black)}

\end{figure}

The computational domain is $\left[-5,5\right]$ and at the initial
time the shock is located at $x=-4$. The mesh is made of 1000 uniform
cells. The solution is plotted on Figure \ref{fig:Density Shu Osher}
at time $t=1.8$. M2 scheme is known to behave quite poorly on this
test and is indeed outperformed by M32 and M432. M432 is giving an
extra precision but at the price of some low amplitude oscillations
close to the main contact discontinuity. Those can be mitigated with
a tighter tuning of the contact discontinuity threshold if needed.
In terms of computation time, M32 is 8\% slower and M432 is 15\% slower
than M2. In 2D, M32 is 30\% slower than M2 and M432 is 90\% slower
than M2. For 3D, M32 is 40\% slower than M2 and M432 is 240\% slower
than M2. (To compare only the effect of the flux function on the CPU
time, the integration with Gauss points was kept even with M2)

\subsection{\label{subsec:Smooth-test-case}Smooth test case}

This test case propagates a smooth density wave into a periodic domain
$\left[0,2\right]$ with initial conditions:

\begin{equation}
\rho=1+0.2\sin\left(\pi\overrightarrow{x}\right),\qquad v=0.25,\qquad p=1\qquad\overrightarrow{x}:position\,vector\label{eq: smooth test case}
\end{equation}

The solution is compared to the initial conditions at $t=8$ (1 period)
in the $L{{}^2}$ norm. A 2D Cartesian mesh, a 2D pseudo unstructured
mesh and a 3D Cartesian mesh are considered. The pseudo unstructured
mesh is made of Cartesian cells divided into 4 triangles along the
quadrangle diagonals. The tables below show the results for M432 and
M4. The fourth order accuracy is obtained numerically in all cases
as soon as the resolution is fine enough so that no M2 scheme activation
occurs for M432.
\begin{lyxlist}{00.00.0000}
\item [{%
\begin{tabular}{|c|c|c|c|c|c|c|}
\hline 
Quadrangle number & $50^{2}$ & $100^{2}$ & $200{{}^2}$ & $400^{2}$ & $800^{2}$ & $1600{{}^2}$\tabularnewline
\hline 
\hline 
M432 $L{{}^2}$ Error & 2.694e-5 & 1.690e-6 & 1.057e-7 & 6.608e-9 & 4.129e-10 & 2.582e-11\tabularnewline
\hline 
error ratio & N/A & 15.959 & 15.989 & 15.996 & 16.004 & 15.991\tabularnewline
\hline 
convergence order & N/A & 3.944 & 3.998 & 3.999 & 4.000 & 3.999\tabularnewline
\hline 
\end{tabular}}]~
\item [{%
\begin{tabular}{|c|c|c|c|c|c|}
\hline 
Triangle number & $4\times50{{}^2}$ & $4\times100{{}^2}$ & $4\times200{{}^2}$ & $4\times400{{}^2}$ & $4\times800{{}^2}$\tabularnewline
\hline 
\hline 
M432 $L{{}^2}$ Error & 5.755e-6 & 3.601e-7 & 2.254e-8 & 1.416e-9 & 9.037e-11\tabularnewline
\hline 
error ratio & N/A & 15.982 & 15.976 & 15.918 & 15.669\tabularnewline
\hline 
convergence order & N/A & 3.998 & 3.997 & 3.990 & 3.958\tabularnewline
\hline 
\end{tabular}}]~
\item [{%
\begin{tabular}{|c|c|c|c|c|}
\hline 
Hexahedron number & $16^{3}$ & $32^{3}$ & $64^{3}$ & $128^{3}$\tabularnewline
\hline 
\hline 
M432/M4 $L{{}^2}$ Error & 1.595e-2/2.614e-3 & 3.678e-3/1.709e-4 & 1.080e-5 & 6.766e-7\tabularnewline
\hline 
error ratio & N/A & 4.2550/15.295 & 340.56/15.824 & 15.962\tabularnewline
\hline 
convergence order & N/A & 2.063/3.911 & 18.45/3.978 & 3.995\tabularnewline
\hline 
\end{tabular}}]~
\end{lyxlist}

\subsection{\label{subsec:Mach-20-bow}Mach 20 bow shock }

\begin{figure}[H]
\begin{centering}
\begin{minipage}[t]{0.3\textwidth}%
\begin{center}
\includegraphics[width=1\textwidth]{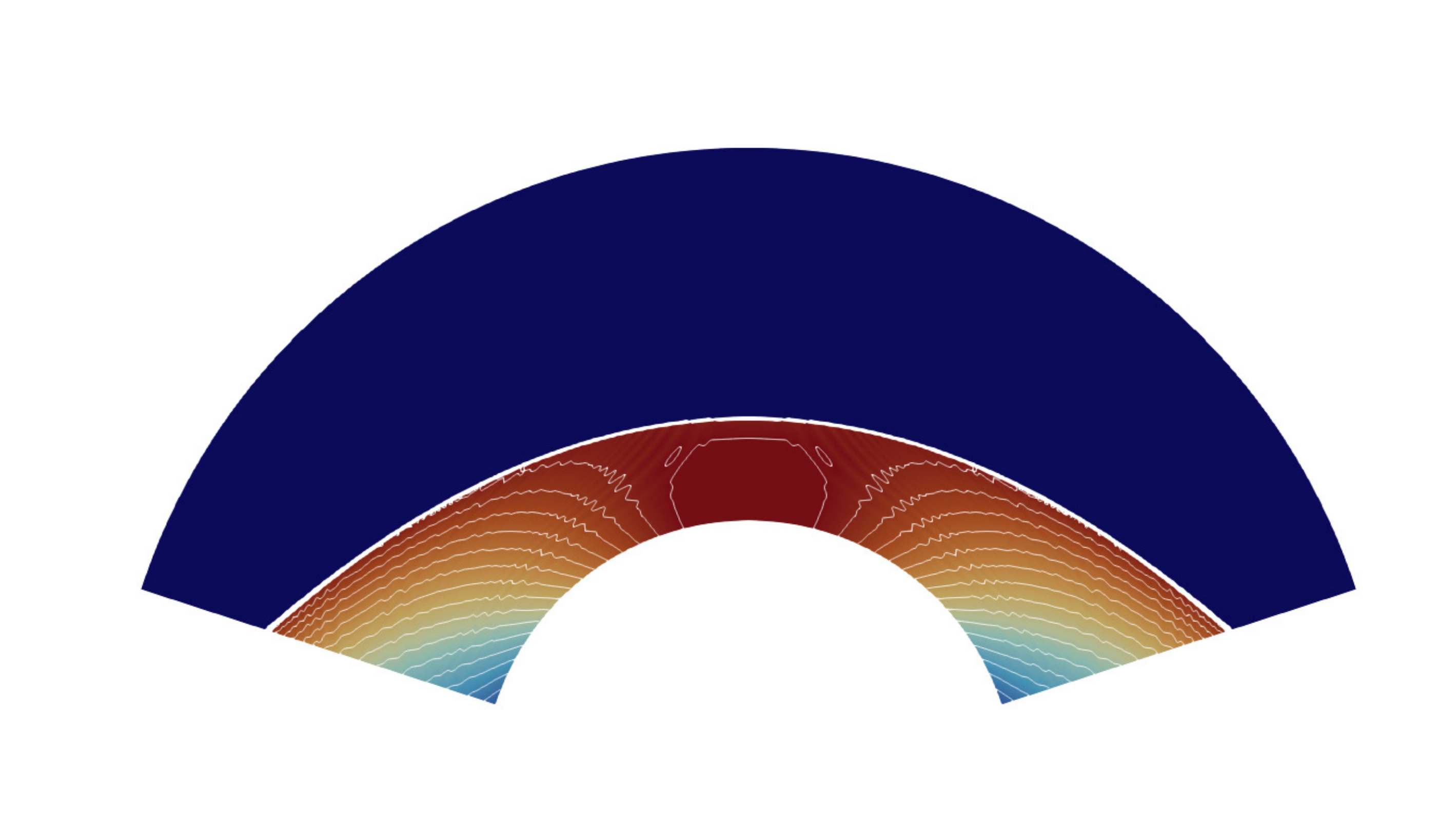}
\par\end{center}%
\end{minipage}\ %
\begin{minipage}[t]{0.3\textwidth}%
\includegraphics[width=1\textwidth]{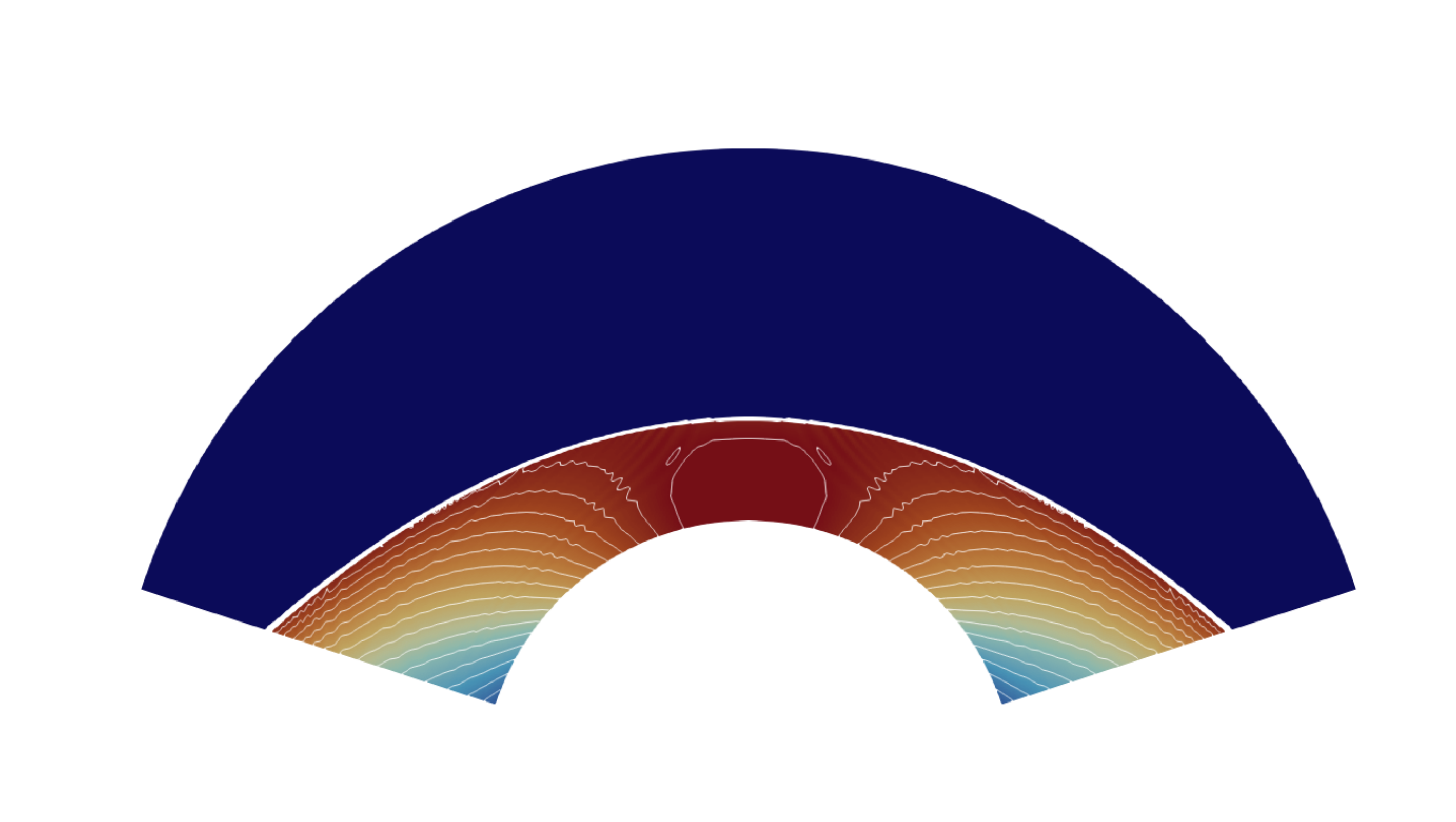}%
\end{minipage}\ %
\begin{minipage}[t]{0.3\textwidth}%
\includegraphics[width=1\textwidth]{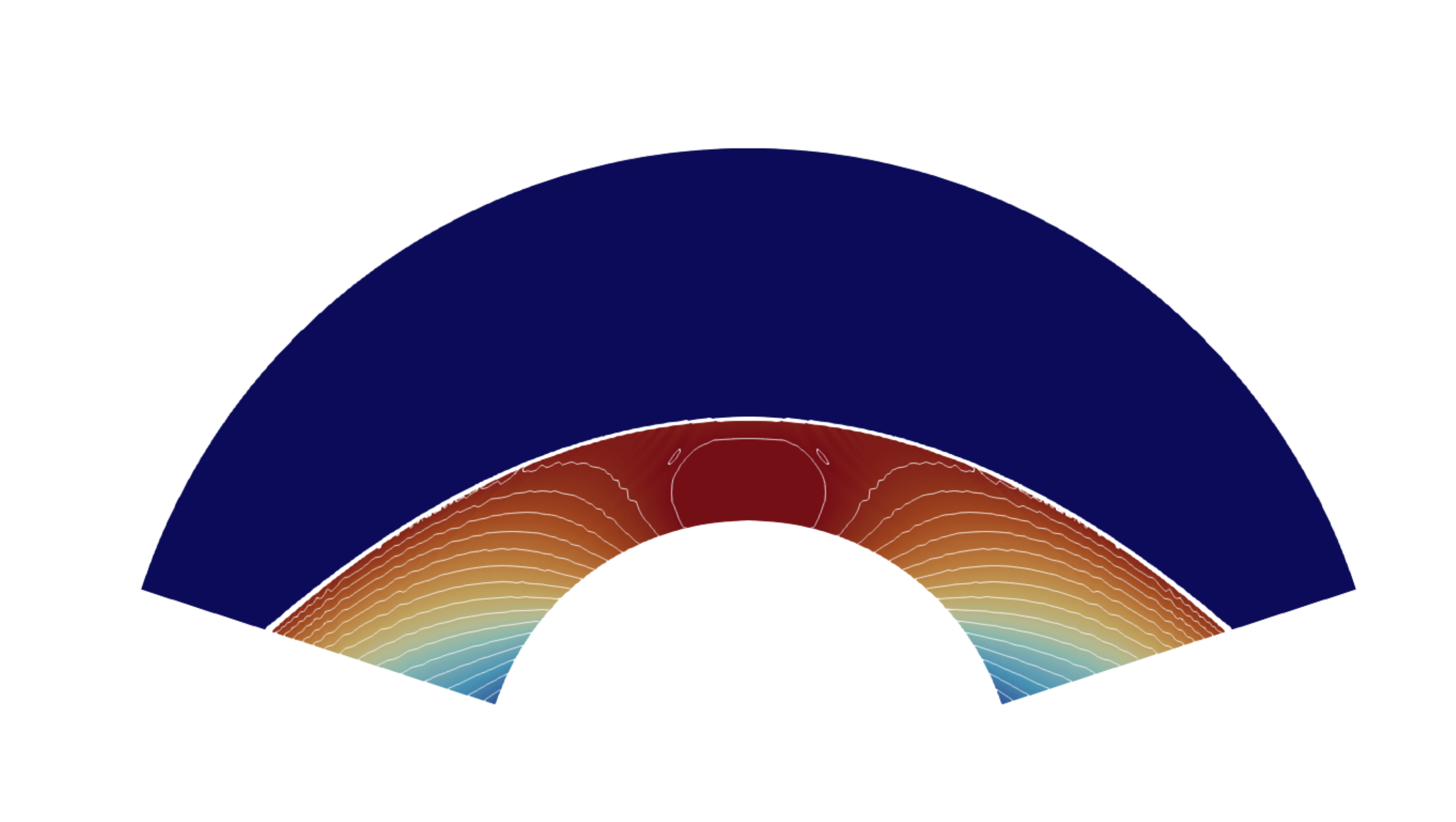}%
\end{minipage}
\par\end{centering}
\caption{\label{fig:Mach 20 bow shock}density for the Mach 20 bow shock with
20 contour levels, color scale ranges from 1.5 (blue) to 8.5 (red),
M432 left, M32 center, M2 right}
\end{figure}

This test aims at validating the ability of the schemes to handle
very strong shocks. The mesh is made of 360x480 quadrangles following
a curvilinear grid. External flow conditions are $\rho=1.4$, $p=1$,
$u=20$. M2, M32 and M432 results are shown on Figure \ref{fig:Mach 20 bow shock},
all schemes captures the detached shock without any stability issue.
There is no real added value from using M32 or M432 with respect to
M2 on this type of test case.

\subsection{\label{subsec:Low-Mach-channel}Low Mach channel with a bump}

\begin{figure}[H]
\centering
\begin{centering}
\includegraphics[scale=0.3,bb=0bp 300bp 1816bp 800bp,clip]{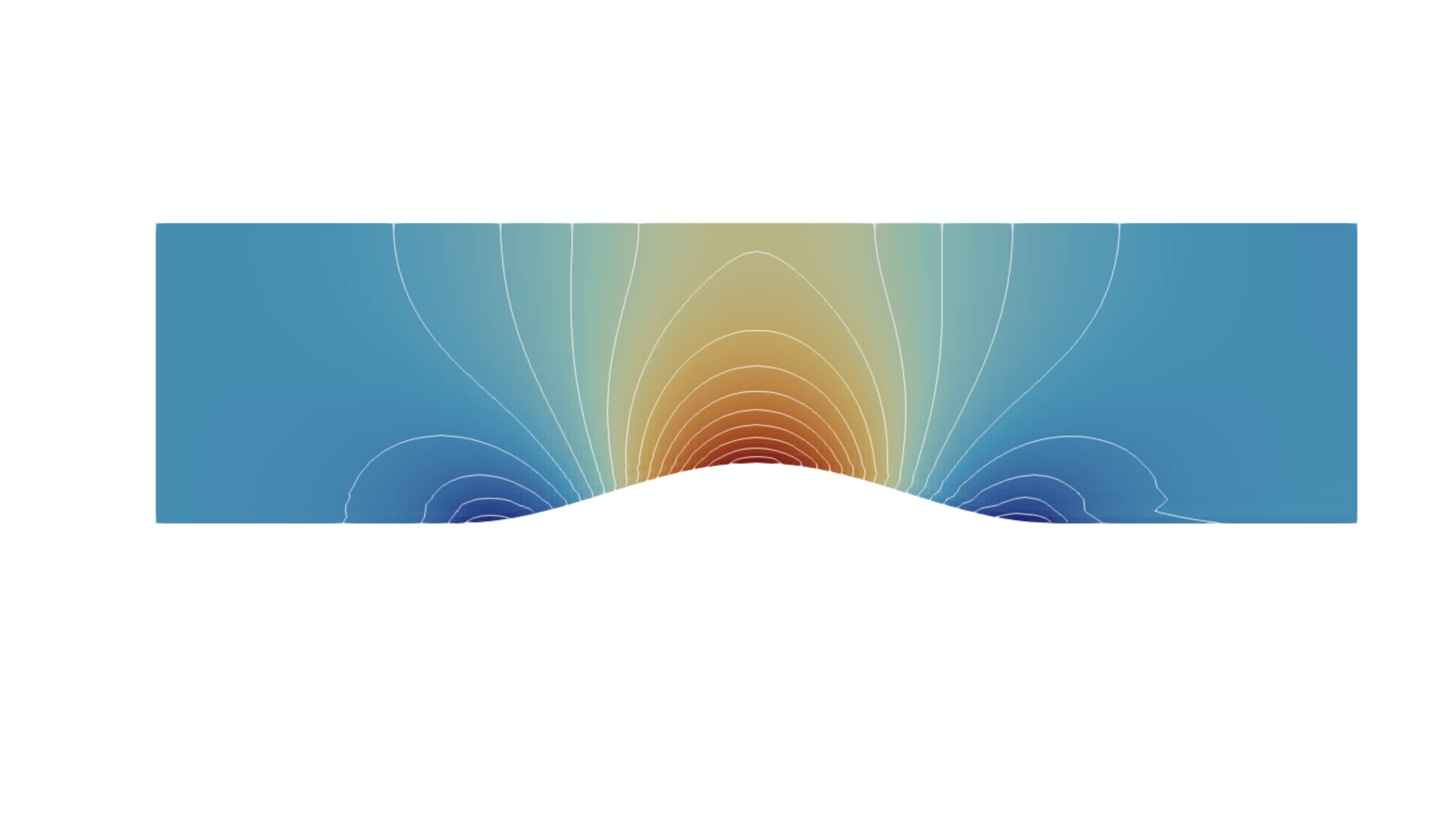}
\par\end{centering}
\includegraphics[scale=0.3,bb=0bp 300bp 1816bp 800bp,clip]{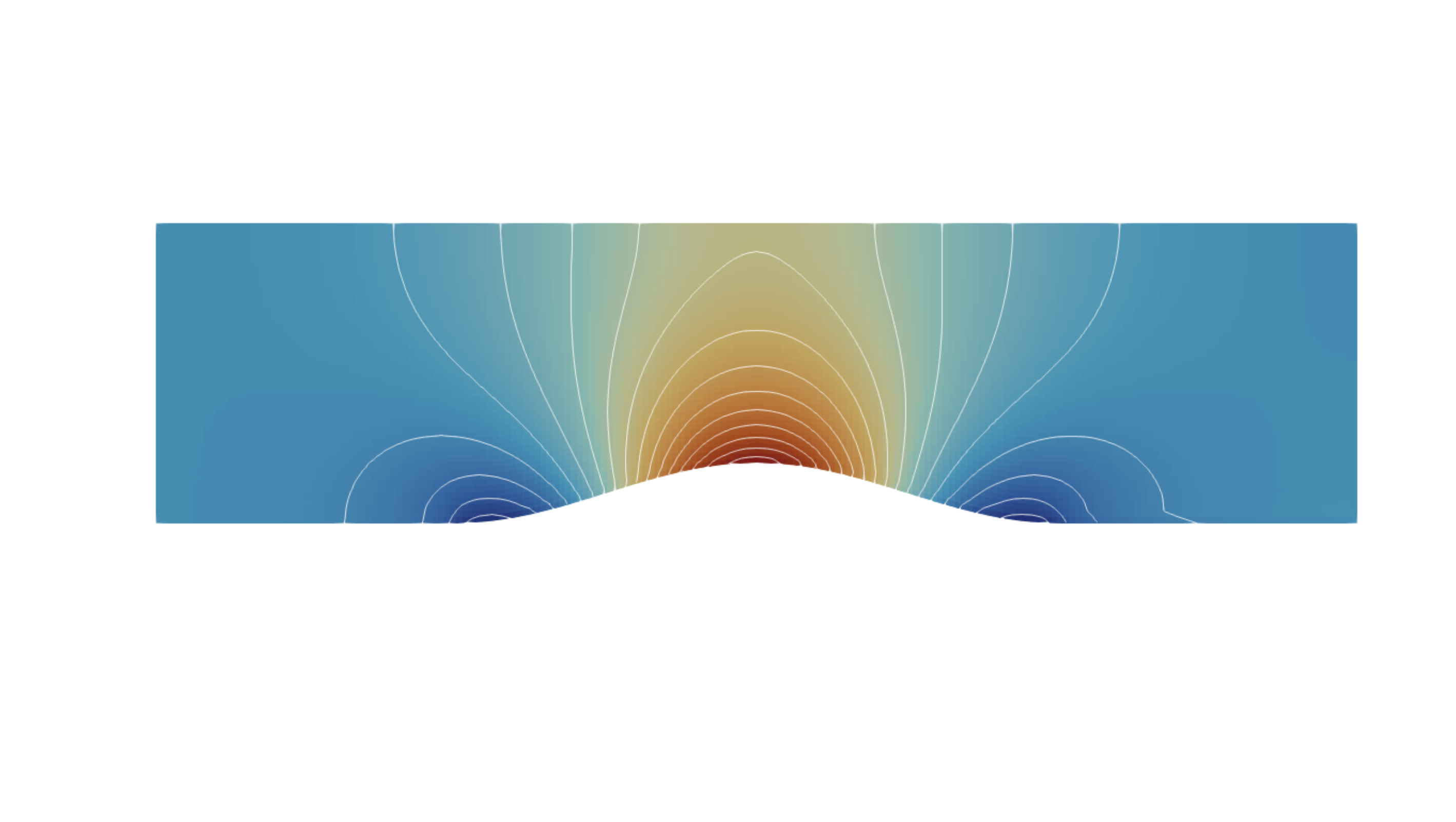}

\includegraphics[scale=0.3,bb=0bp 300bp 1816bp 800bp,clip]{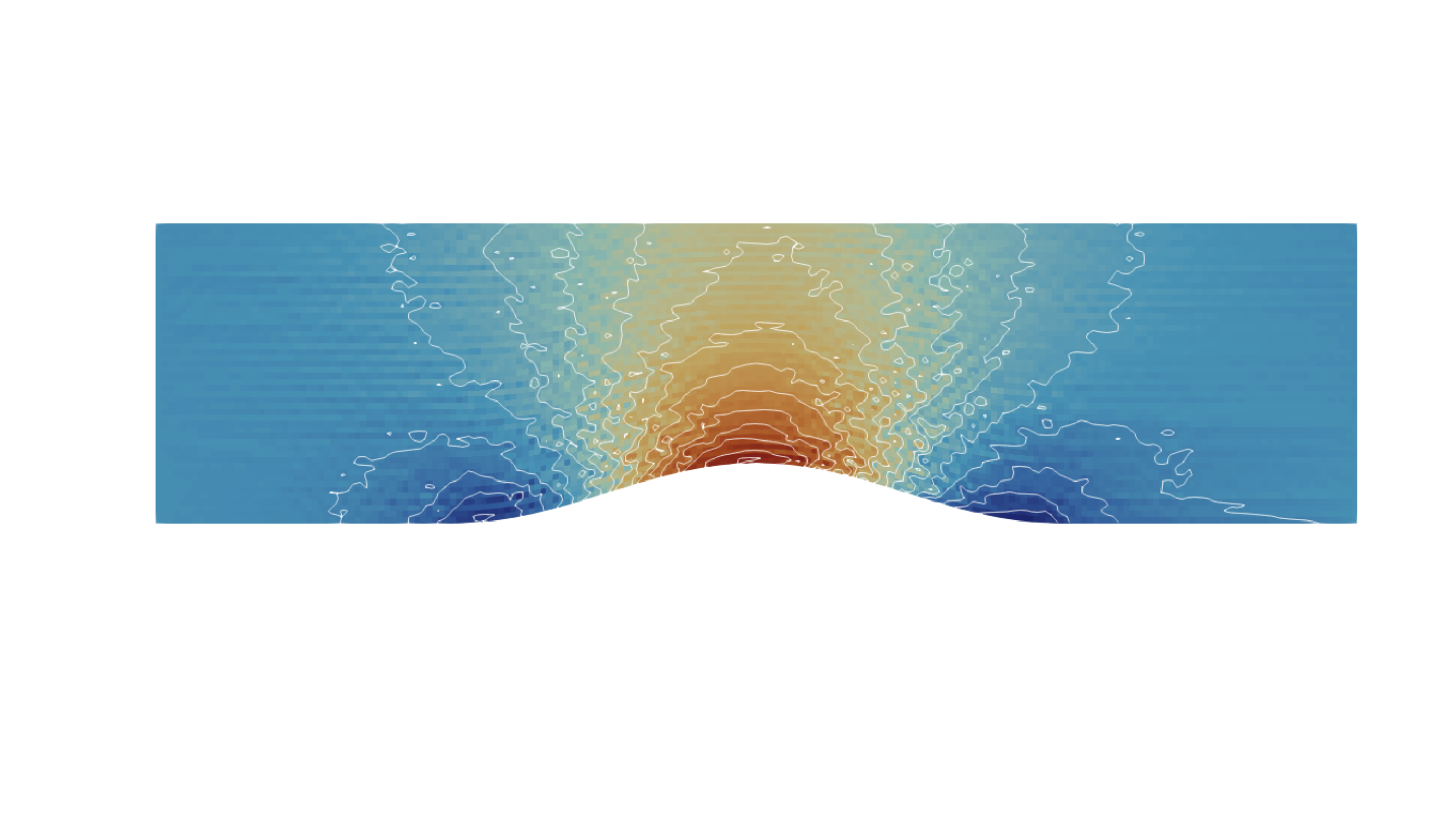}

\caption{\label{fig:Mach channel}Mach number for the low Mach Channel with
20 contour levels, color scale ranges from 0.008 (blue) to 0.015 (red)
for M432 (top), M32 (middle) and M2 (bottom)}

\end{figure}

This test aims at validating the low Mach behavior of the scheme and
is taken from \citep{key-17}. A 0.01 Mach flow is considered in a
2D channel with a bump. The mesh is made of $200\times50$ quadrangles
following a curvilinear grid. Figure \ref{fig:Mach channel} shows
that the appropriate Mach number field is recovered by M432 and M32
schemes with a good qualitative agreement with the results in \citep{key-17}.
M2 scheme results lag far behind for this test.

\subsection{\label{subsec:2D-Riemann-problem}2D Riemann problem}

A classical 2D Riemann problem is considered using 2000x2000 Cartesian
cells. With the first column referring to the lower left quadrant,
second column to the upper left quadrant, third column to lower right
quadrant and last column to the upper left quadrant, the initial conditions
are:

\begin{equation}
\begin{array}{cccc}
\begin{array}{l}
\rho=\frac{77}{558}\\
p=\frac{9}{31}\\
u=\frac{4}{\sqrt{11}}\\
v=\frac{4}{\sqrt{11}}
\end{array} & \begin{array}{l}
\rho=\frac{33}{62}\\
p=0.3\\
u=\frac{4}{\sqrt{11}}\\
v=0
\end{array} & \begin{array}{l}
\rho=\frac{33}{62}\\
p=0.3\\
u=0\\
v=\frac{4}{\sqrt{11}}
\end{array} & \begin{array}{l}
\rho=1.5\\
p=1.5\\
u=0\\
v=0
\end{array}\end{array}\label{eq: 2D Riemann}
\end{equation}

\begin{figure}[H]
\begin{centering}
\includegraphics[scale=0.4]{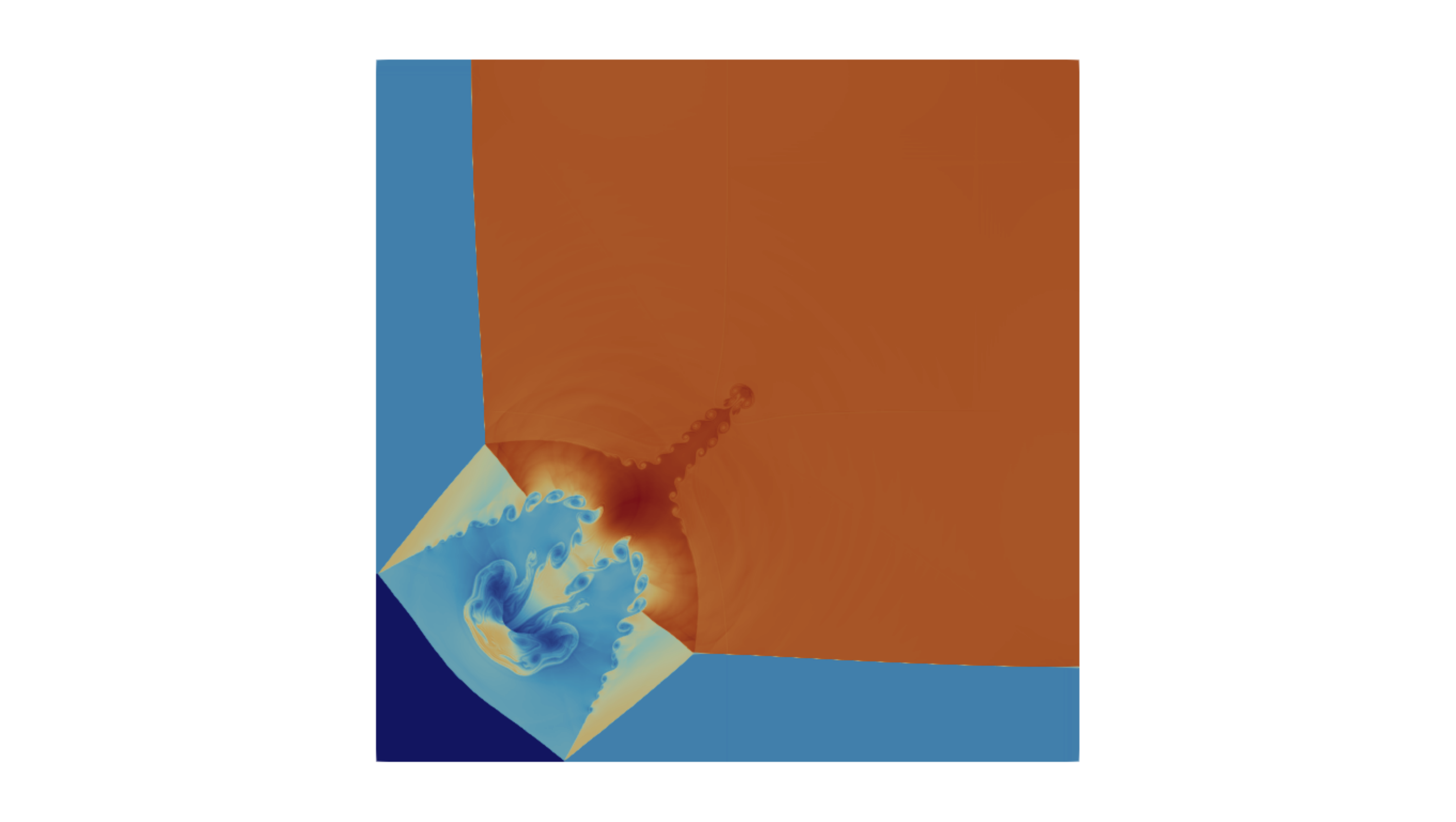}
\par\end{centering}
\caption{\label{fig:Density 2D Riemann}Density profile for the 2D Riemann
problem, color scales from 0.1(blue) to 1.8(red)}

\end{figure}

The computed density using M432 scheme is shown on Figure \ref{fig:Density 2D Riemann}.
As for any high order low dissipation scheme, M432 is prone to symmetry
breaking mechanisms but this was almost cured following the strategy
developed by Fleischmann et al. in \citep{key-19}. It consists in
restoring numerical associativity with extra parenthesis in expressions
where compiler optimization may lose it. Also symmetric formulation
for non binary sums and products shall be used. For instance expression
like $a+b+c$ shall be replaced by $\frac{1}{2}\left(max\left(s_{1},s_{2},s_{3}\right)+min\left(s_{1},s_{2},s_{3}\right)\right)$
with $s_{1}=(a+b)+c$, $s_{2}=(c+a)+b$ and $s_{3}=(b+c)+a$. At lower
resolution, the solution is perfectly symmetric. But at 2000x2000,
symmetry breaking phenomena start to appear. A possible fix is to
reorder the polynomial stencil in a symmetric way and also solve the
QR least square problem for reconstructions in a symmetric way.

\subsection{\label{subsec:Cylinder-wake}Cylinder wake}

\begin{figure}[H]
\noindent\begin{minipage}[t]{1\columnwidth}%
\begin{center}
\includegraphics[width=1\textwidth]{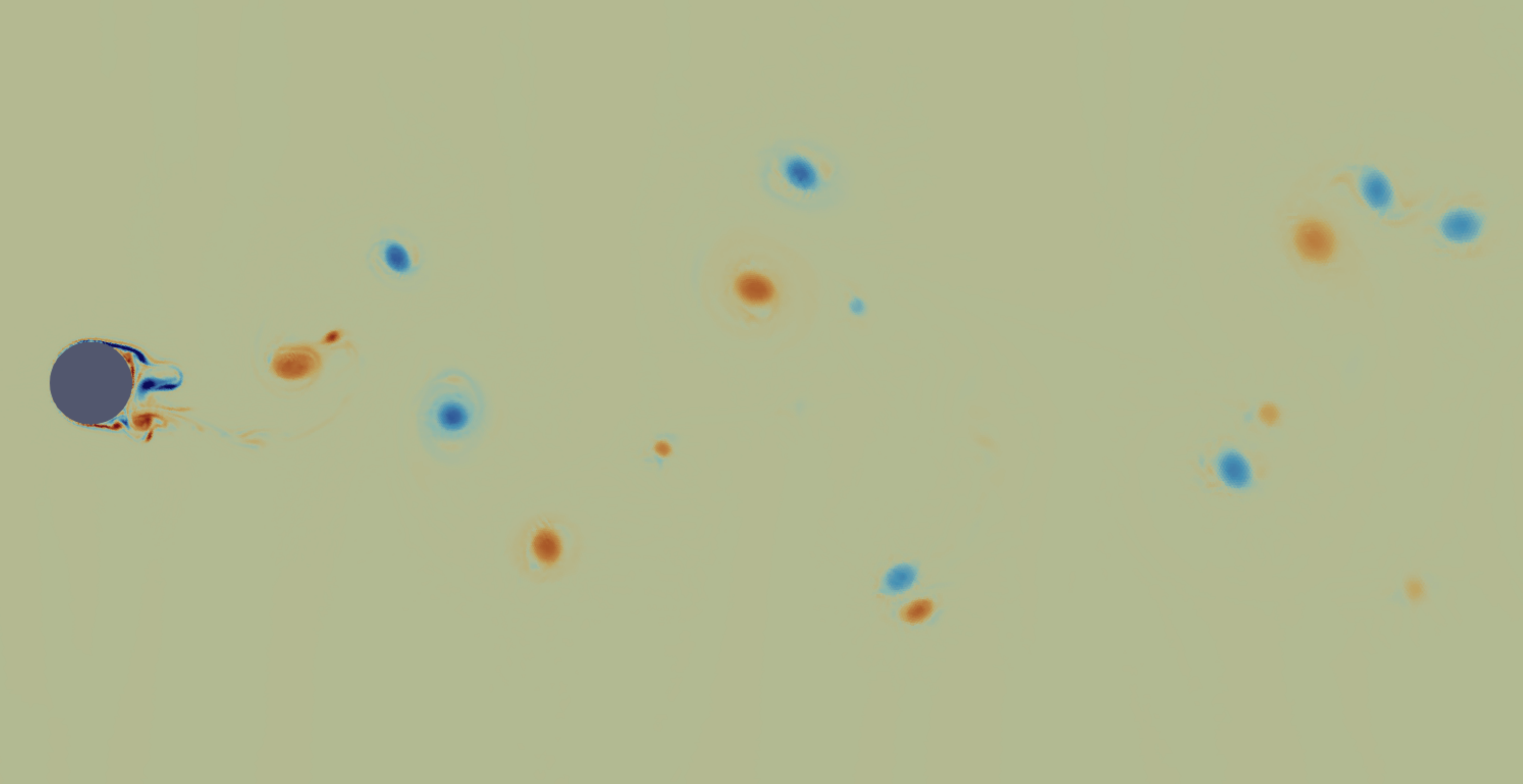}
\par\end{center}
\caption{\label{fig:Cylinder-fine mesh}Cylinder wake vorticity on fine mesh
using M432}
\end{minipage}\vspace{\baselineskip}

\noindent\begin{minipage}[t]{1\columnwidth}%
\begin{minipage}[t]{0.45\textwidth}%
\begin{center}
\includegraphics[width=0.9\textwidth]{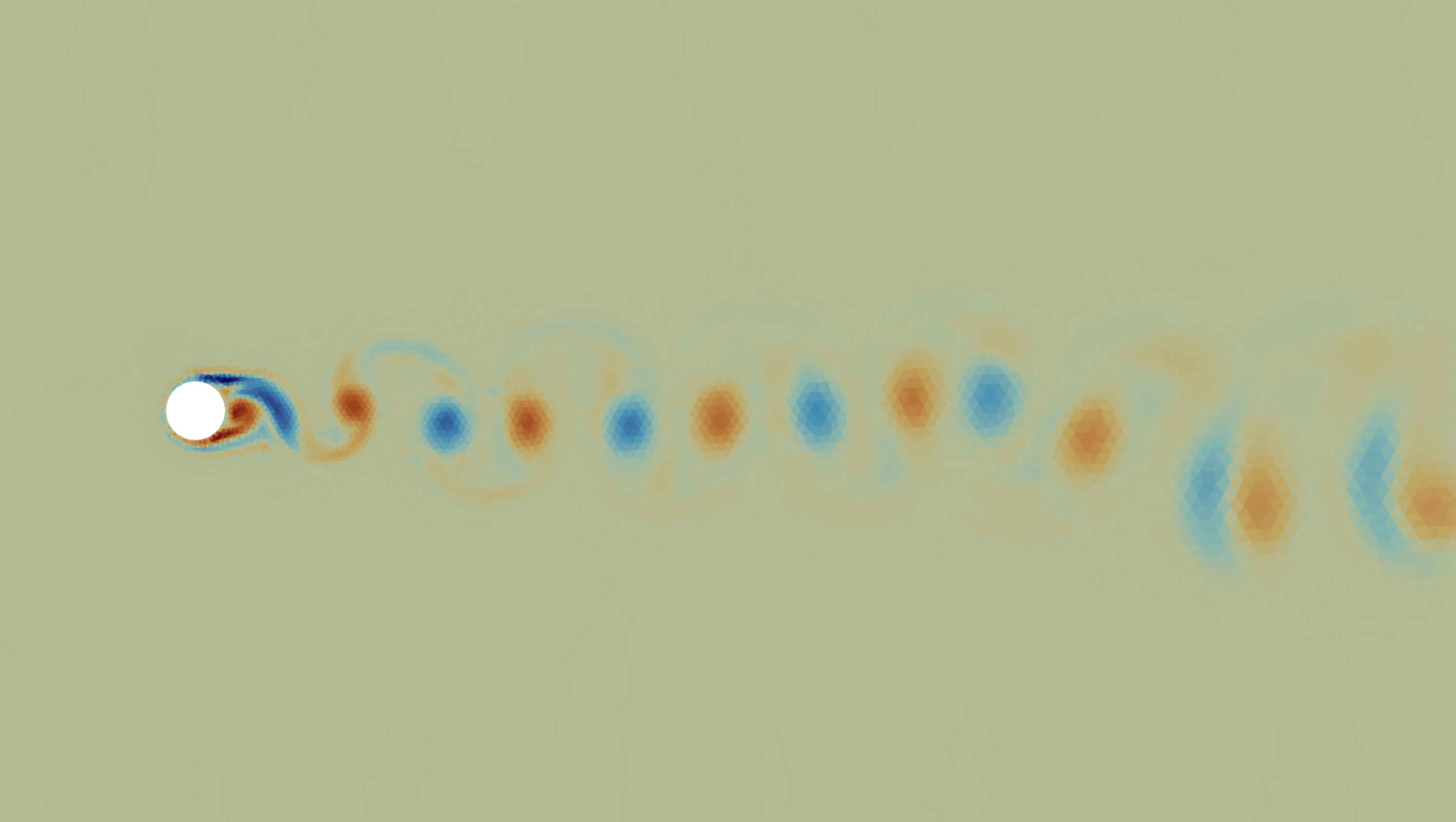}
\par\end{center}
\caption{\label{fig:Cylinder-M432}Cylinder wake vorticity on coarse mesh using
M432}
\end{minipage}\hfill{}%
\begin{minipage}[t]{0.45\textwidth}%
\begin{center}
\includegraphics[width=1\textwidth]{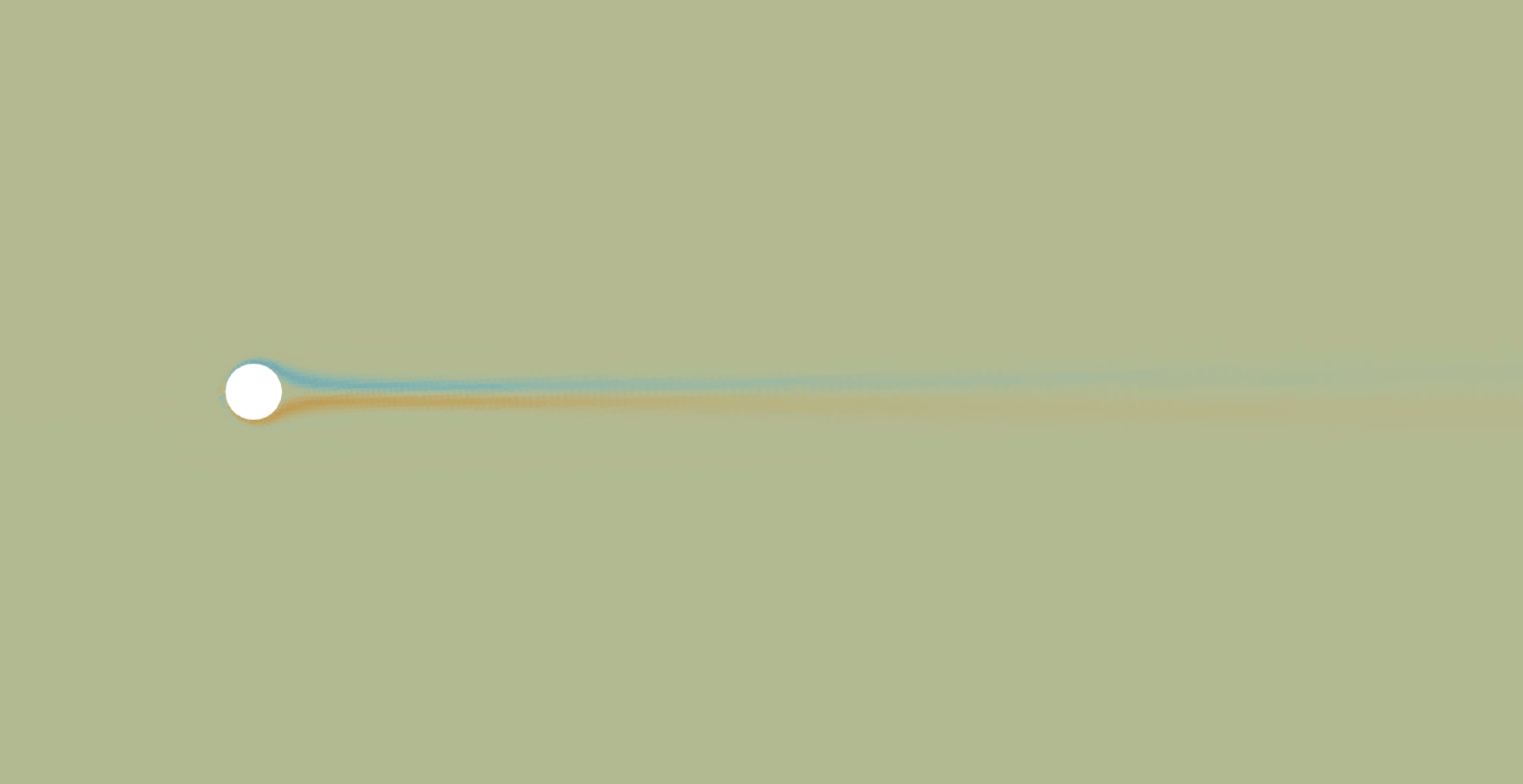}\caption{\label{fig:Cylinder-M2}Cylinder wake vorticity on coarse mesh using
M2}
\par\end{center}%
\end{minipage}%
\end{minipage}

\vspace{\baselineskip}

\begin{minipage}[t]{0.45\textwidth}%
\begin{center}
\includegraphics[width=0.9\textwidth]{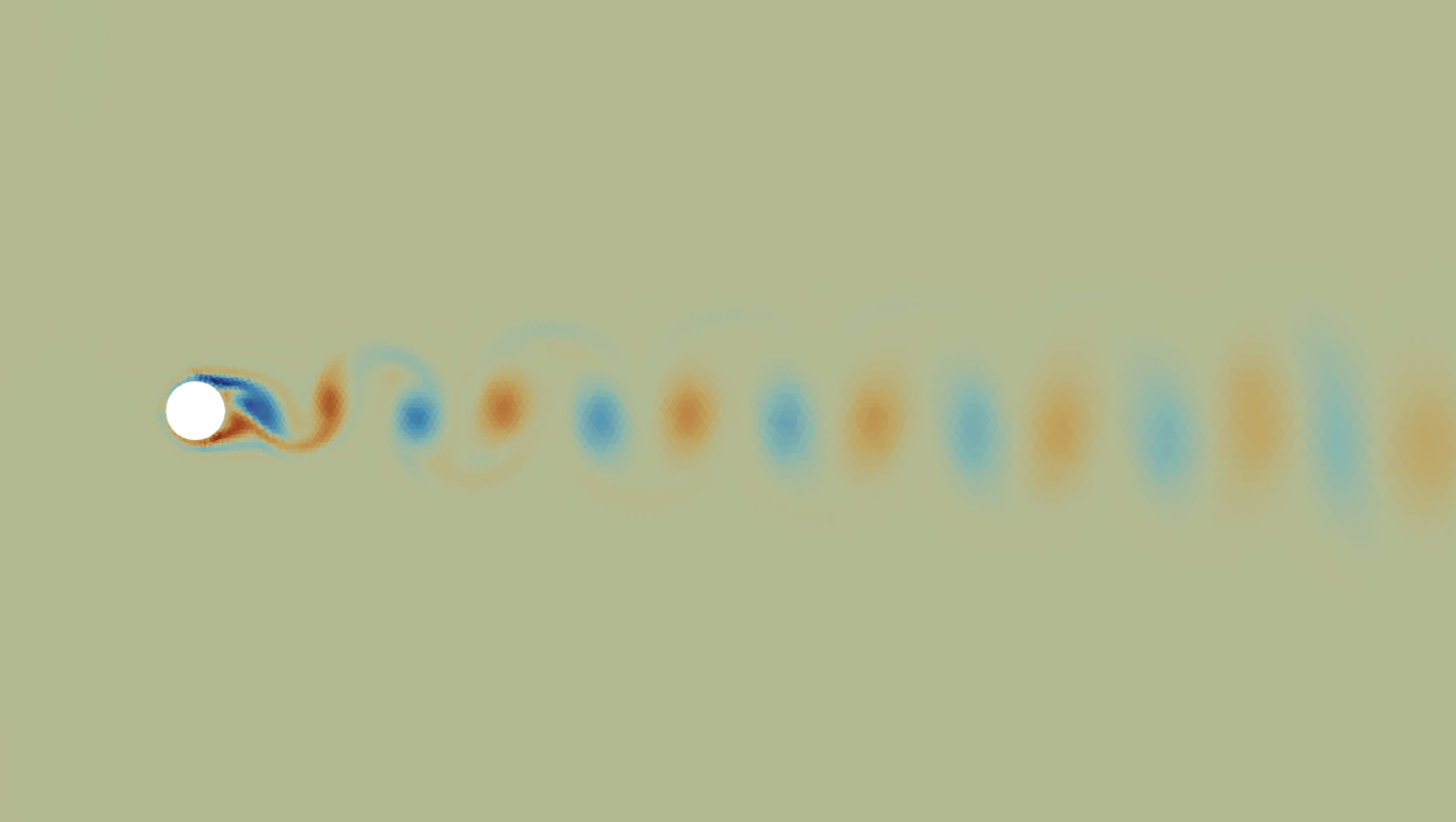}
\par\end{center}
\caption{\label{fig:Cylinder-M32}Cylinder wake vorticity on coarse mesh using
M32}
\end{minipage}\hfill{}%
\begin{minipage}[t]{0.45\textwidth}%
\begin{center}
\includegraphics[width=1\textwidth]{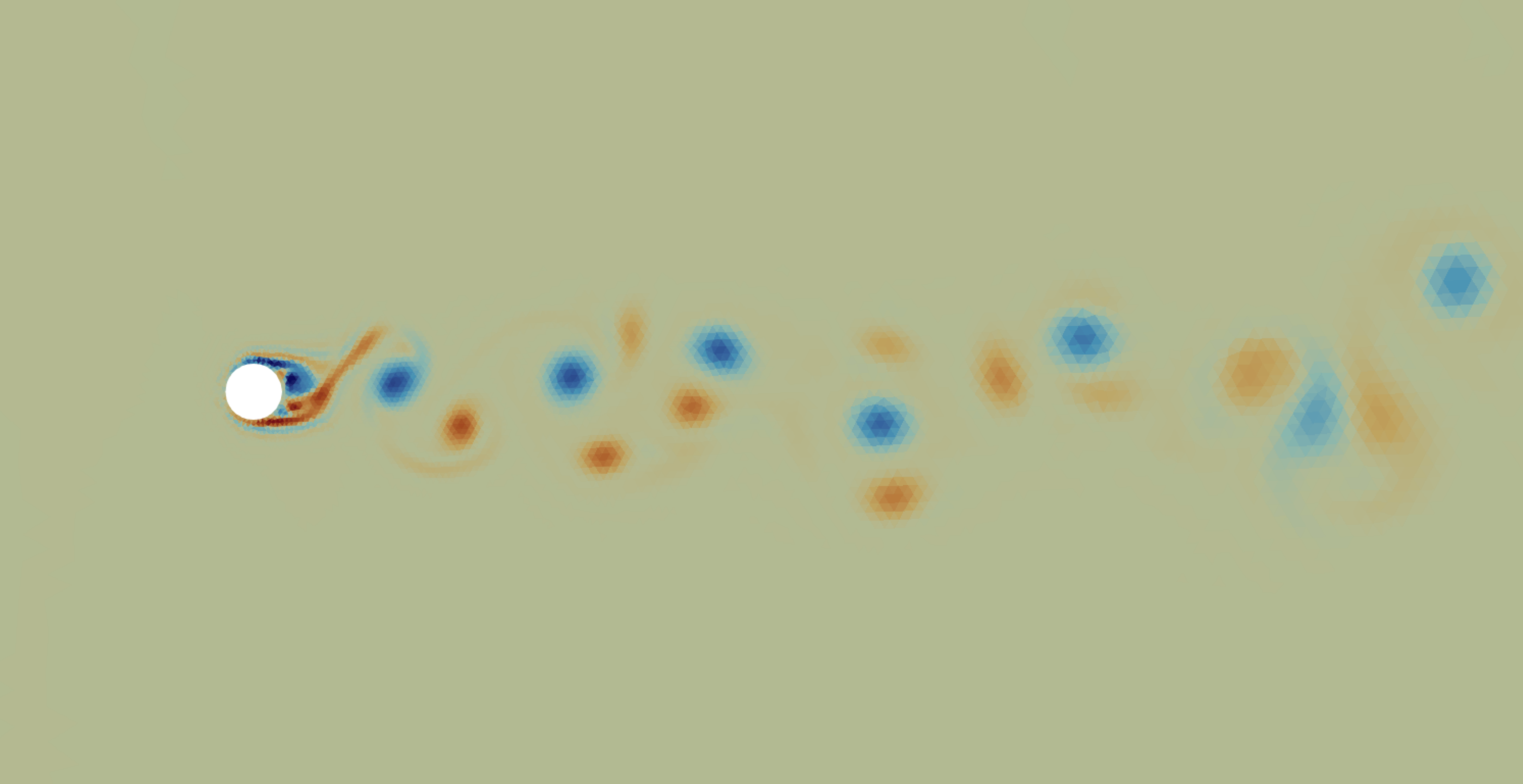}
\par\end{center}
\caption{\label{fig:Cylinder-M4}Cylinder wake vorticity on coarse mesh using
M4}
\end{minipage}
\end{figure}

In this section a low Mach flow around a cylinder is considered. The
cylinder diameter is $d=0.06m$ in a computational domain of $1.8m\times1.2m$.
The external flow has an inlet velocity of $u=50m/s$ with a pressure
of $p=10^{5}Pa$ and a temperature of $T=300K$. The viscosity is
taken equal to $\mu=1.935\times10^{-5}Pa.s$. This gives a Reynolds
number of $Re\simeq180000$ and a Mach number of $M\simeq0.14$. Two
triangular meshes are considered, a fine mesh made of 509850 triangles
and a coarse mesh made of 21317 triangles. At this Reynolds number,
the wake is supposed to consist of a turbulent Von Karmann vortex
street which is well captured by M432 scheme on the fine mesh (see
Figure \ref{fig:Cylinder-fine mesh}). Taking the M432 solution on
the fine mesh as a reference, the various schemes are compared on
the coarse mesh on Figures \ref{fig:Cylinder-M432} to \ref{fig:Cylinder-M4}.
The M2 scheme does not start any vortex street at all, the M32 scheme
starts what looks like a dissipative laminar vortex street. With M432,
the vortex street is less dissipative but the scheme hardly catches
any turbulent behavior. Only M4 catches what looks like a coarse turbulent
vortex street. This example makes it clear that M432 scheme could
benefit from a more selective smoothness indicator function.

\subsection{Vorticity generated by a shock wave}

\begin{figure}[H]
\begin{centering}
\includegraphics[scale=0.3]{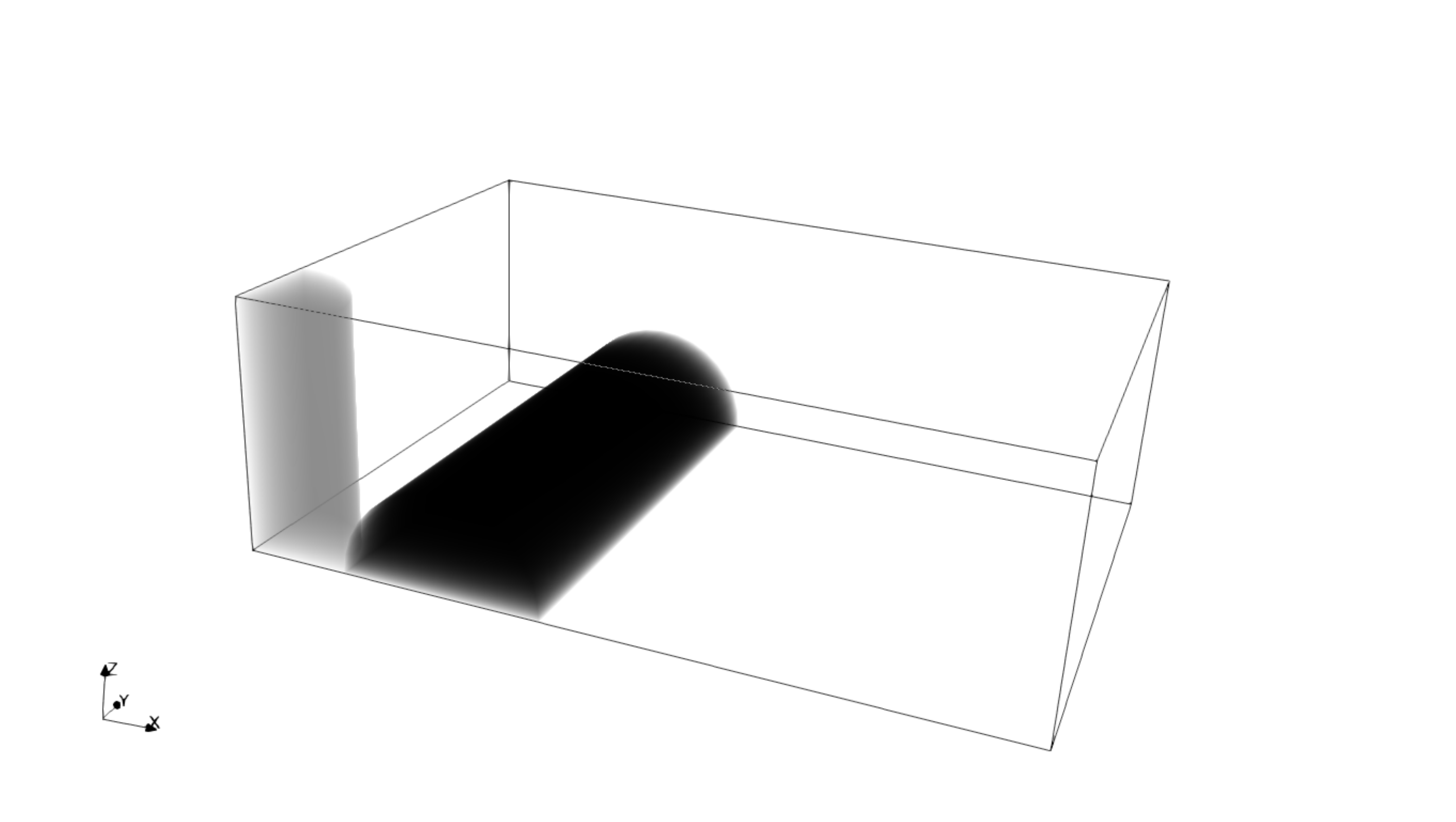}
\par\end{centering}
\caption{\label{fig:Setup of langseth}Setup of the shock generated vorticity
test case}

\end{figure}

\begin{figure}[H]
\begin{minipage}[t]{0.45\textwidth}%
\begin{center}
\includegraphics[width=1\textwidth]{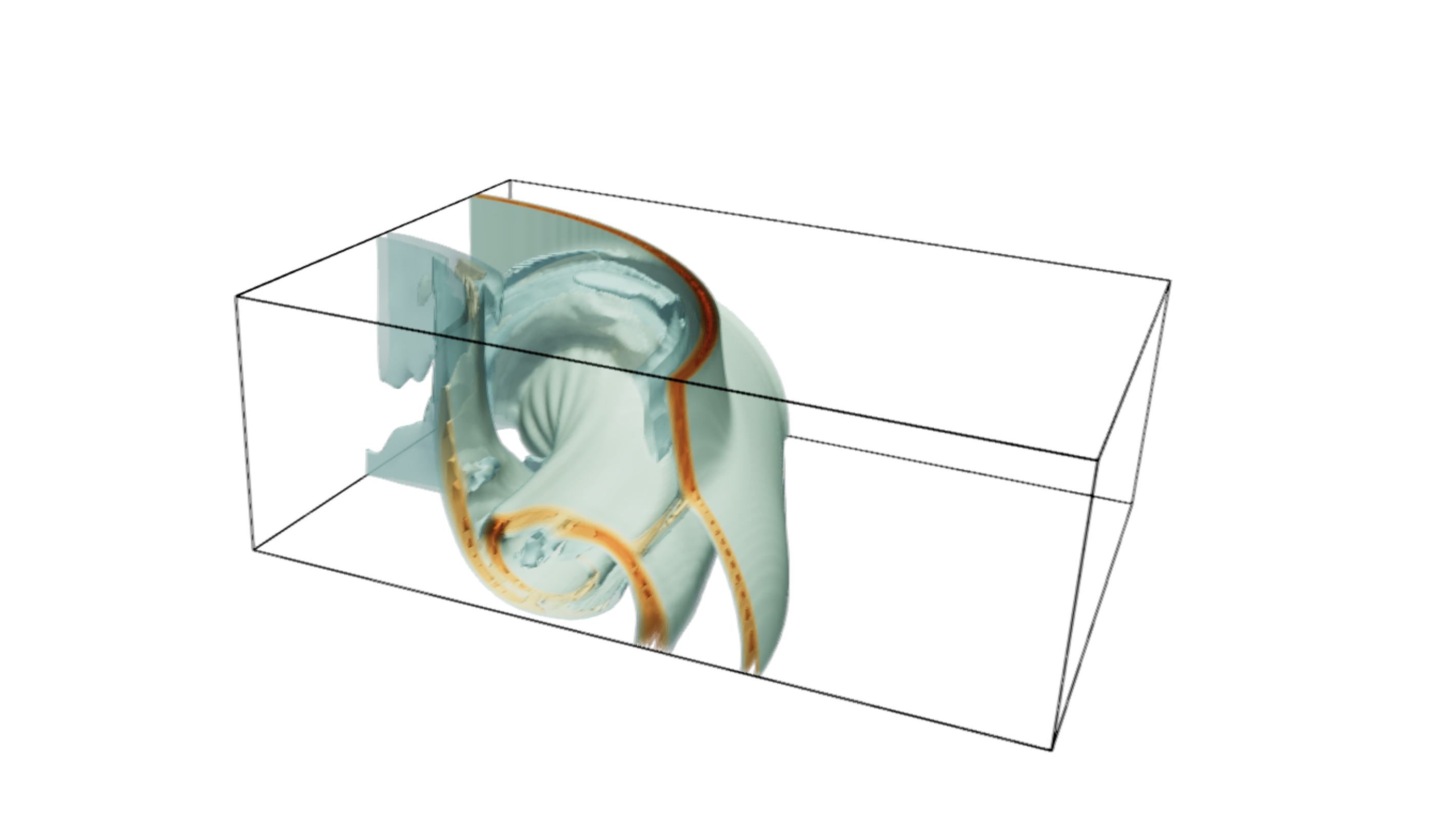}
\par\end{center}
\caption{\label{fig:schlieren hexa}Pseudo-schlieren at $t=0.3$ (hexahedra)}
\end{minipage}\hfill{}%
\begin{minipage}[t]{0.45\textwidth}%
\begin{center}
\includegraphics[width=1\textwidth]{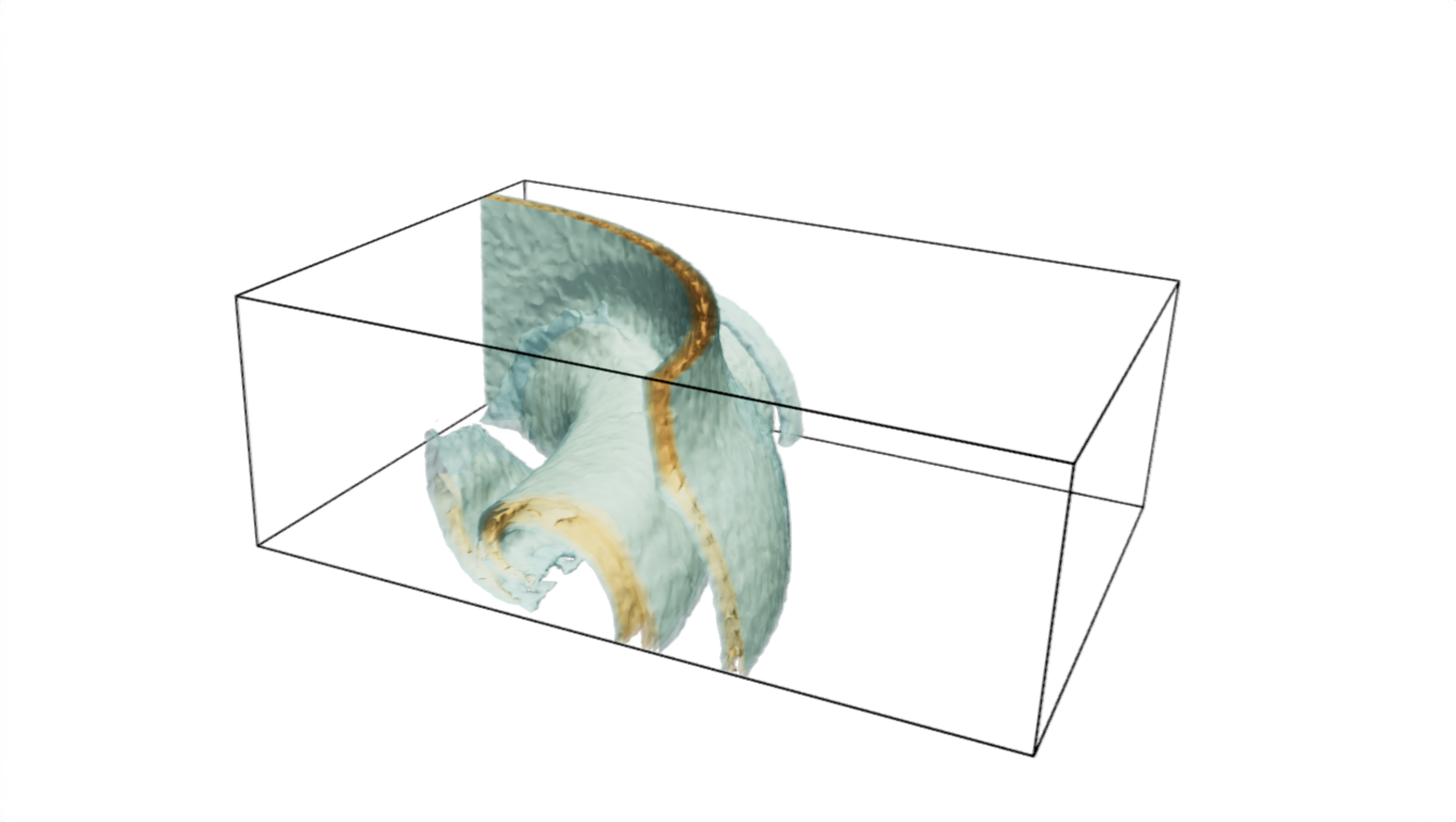}
\par\end{center}
\caption{Pseudo-schlieren $t=0.3$ (tetrahedra)}
\end{minipage}

\begin{minipage}[t]{0.45\textwidth}%
\begin{center}
\includegraphics[width=1\textwidth]{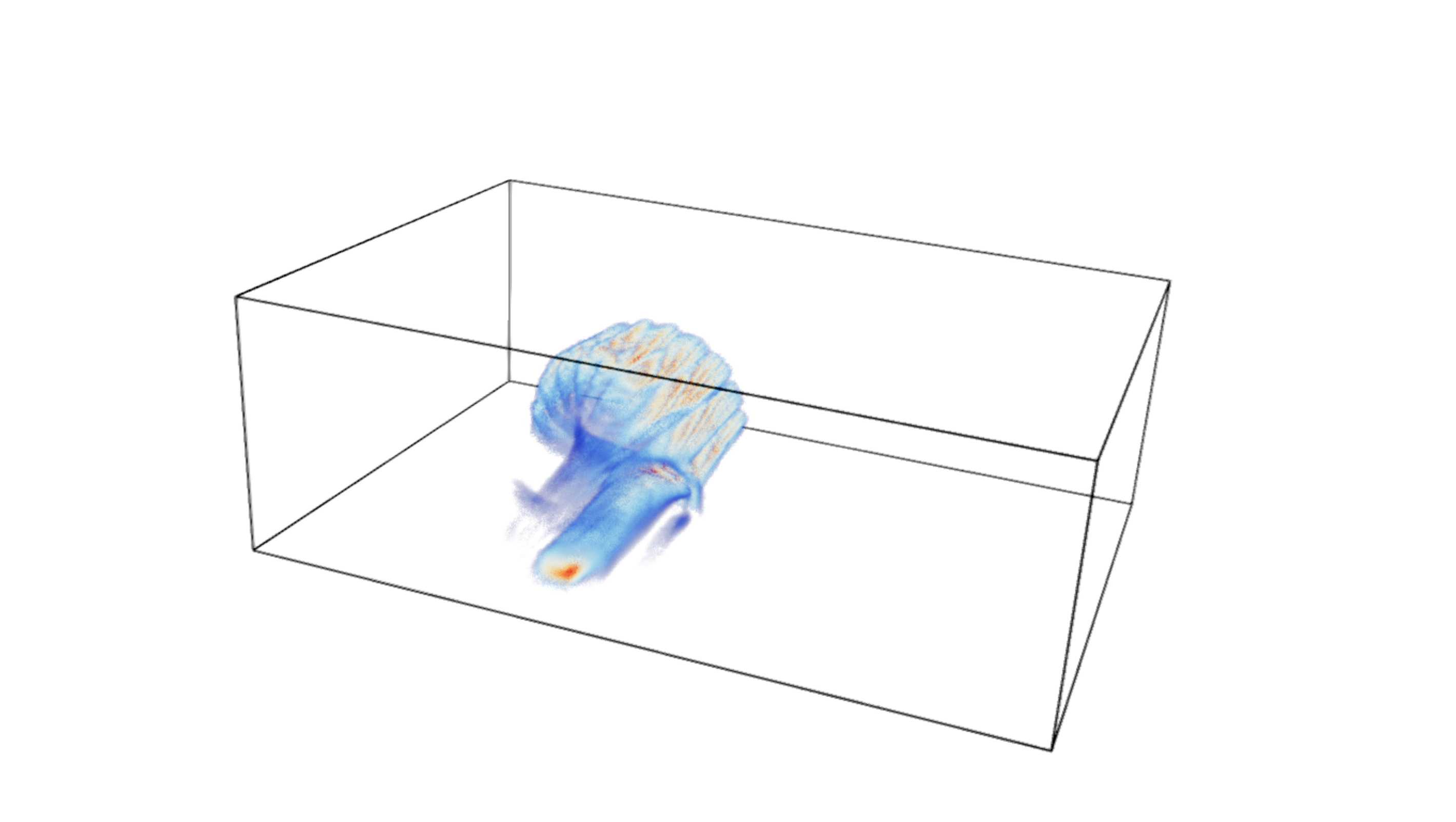}
\par\end{center}
\caption{Vorticity magnitude at $t=0.3$ (hexahedra)}
\end{minipage}\hfill{}%
\begin{minipage}[t]{0.45\textwidth}%
\begin{center}
\includegraphics[width=1\textwidth]{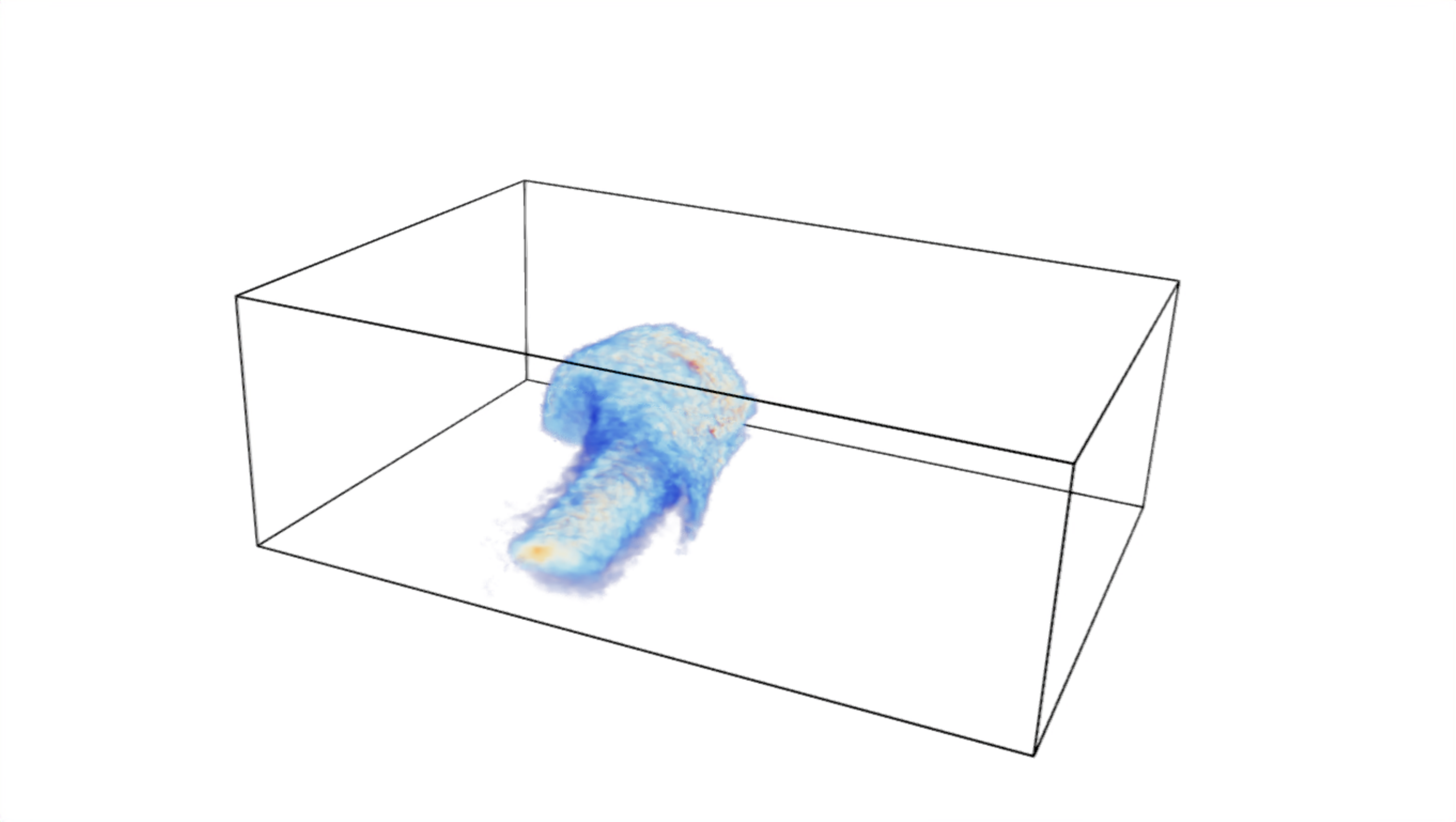}
\par\end{center}
\caption{\label{fig:Vorticity tetra}Vorticity magnitude at $t=0.3$ (tetrahedra)}
\end{minipage}
\end{figure}

In this section a test case taken from \citep{key-24} is considered.
The setup is sketched on Figure \ref{fig:Setup of langseth}. A hexahedral
domain of $\left[1.5\times1.0\times0.5\right]$ is filled with a gas
at rest $\left(\rho=1,p=1,u=v=w=0\right)$ except for two cylindrical
regions. A horizontal half cylinder is filled with a lower density
gas $\left(\rho=0.1,p=1,u=v=w=0\right)$ (black zone on the Figure)
and a corner of the domain is filled with a higher pressure $\left(\rho=1,p=10,u=v=w=0\right)$
(grey zone on the Figure). A shock wave expands from the vertical
cylinder and creates vorticity when it interacts with the lower density
horizontal cylinder in front. Two meshes are considered, a $150\times100\times50$
hexahedral mesh and a mesh made of $741009$ tetrahedra. Both meshes
have roughly the same number of degrees of freedom. Pseudo-schlieren
contours and vorticity volume renderings are presented on Figure \ref{fig:schlieren hexa}
to \ref{fig:Vorticity tetra}. Although the cylindrical surface description
is smoother using tetrahedra, the overall resolution is lower so the
solution is sharper on hexahedra.

\subsection{3D Taylor-Green vortex at Reynolds number equal to 1600 using M4}

This test case aims at evaluating the accuracy of the M4 scheme on
a 3D periodic and transitional flow defined by a simple initial condition:

\begin{equation}
\begin{array}[t]{l}
u=sin\left(x\right)cos\left(y\right)cos\left(z\right)\\
v=-cos\left(x\right)sin\left(y\right)cos\left(z\right)\\
w=0\\
p=p_{0}+\frac{1}{16}\left(cos\left(2x\right)+cos\left(2y\right)\right)\left(cos\left(2z\right)+2\right)
\end{array}\label{eq: Taylor Green Vortex IC}
\end{equation}

\begin{figure}[H]
\begin{minipage}[t]{0.45\textwidth}%
\includegraphics[scale=0.3,bb=300bp 0bp 1500bp 1025bp,clip]{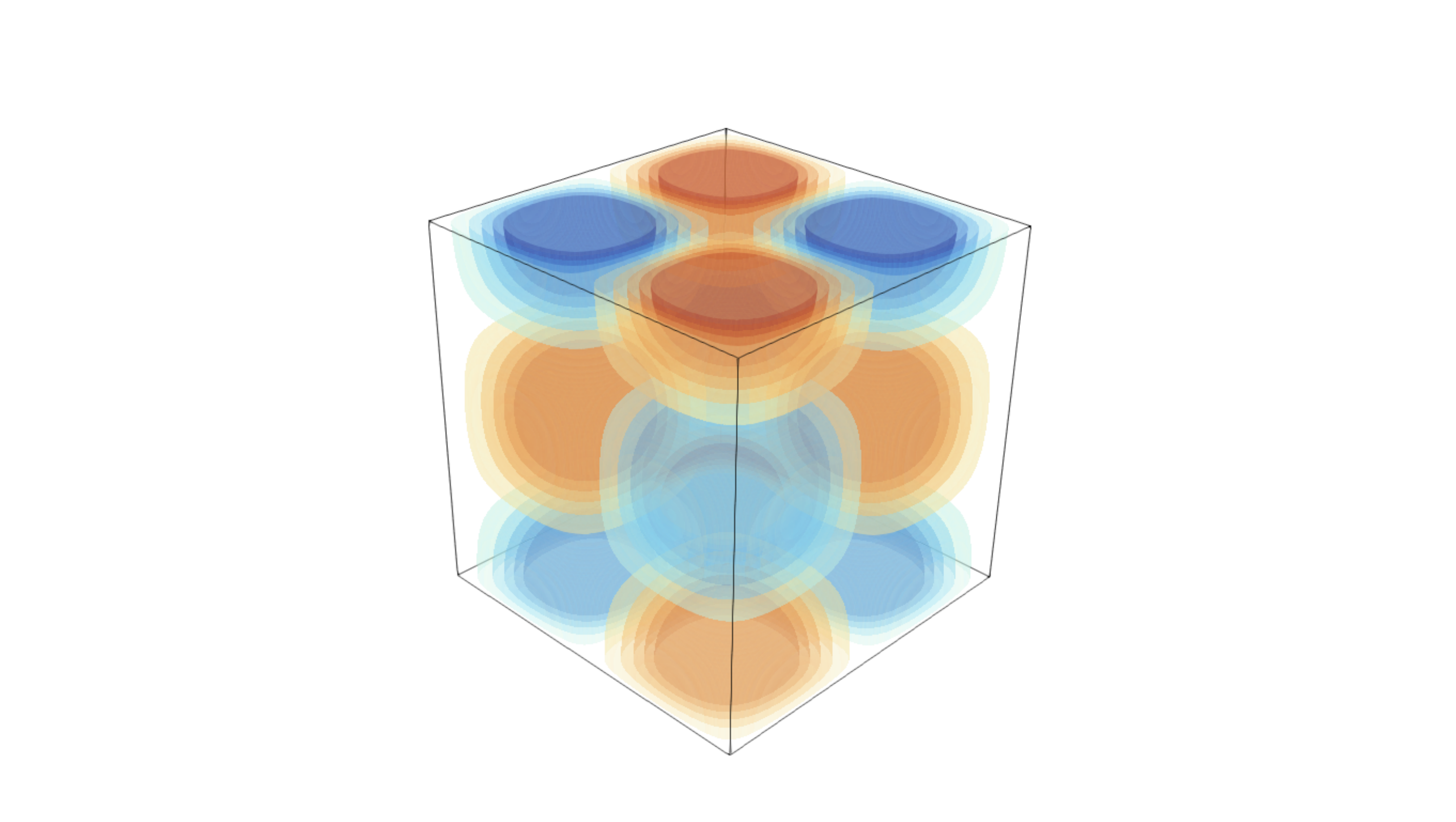}%
\end{minipage}\ %
\begin{minipage}[t]{0.45\textwidth}%
\includegraphics[scale=0.3,bb=300bp 0bp 1500bp 1025bp,clip]{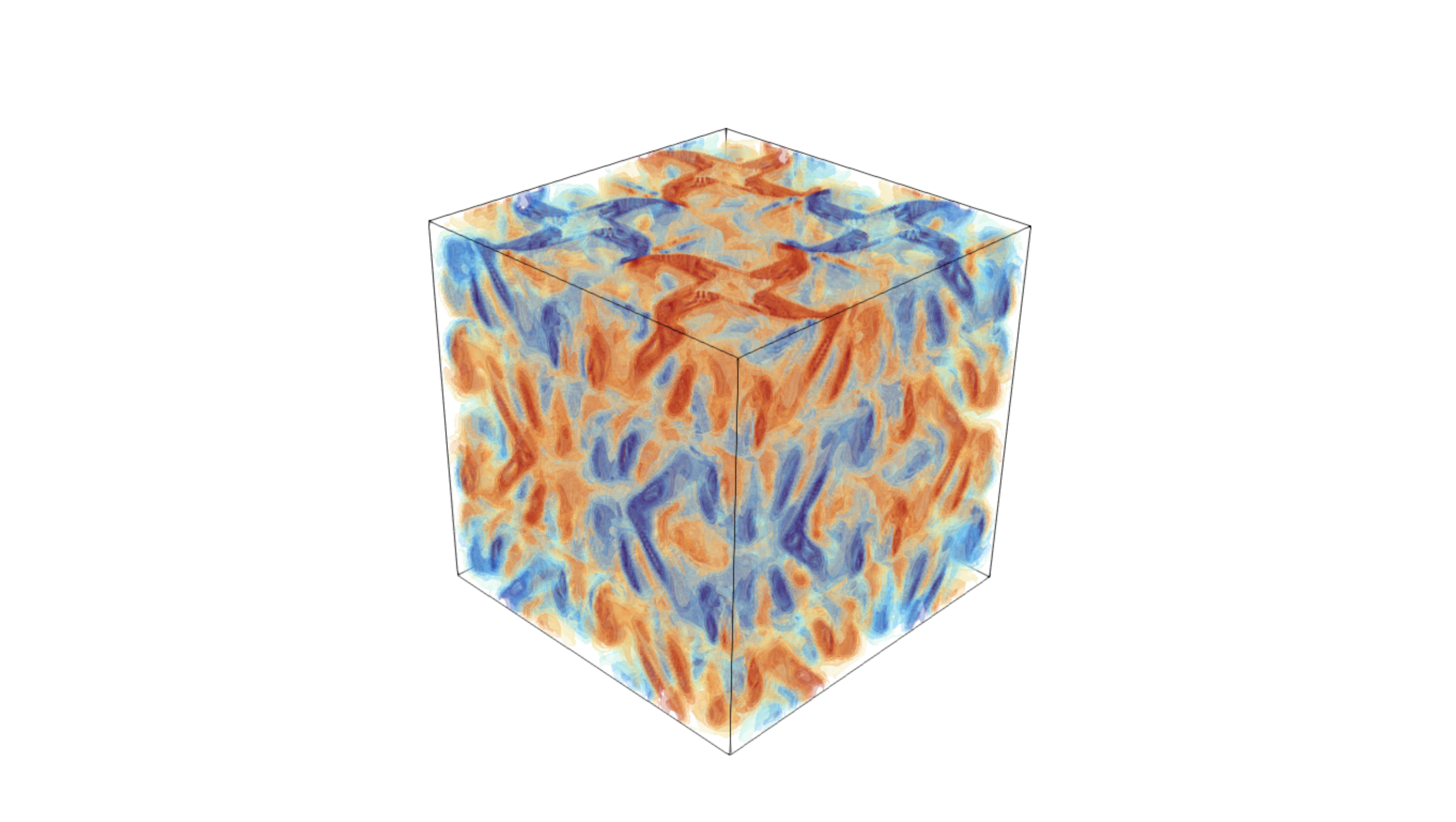}%
\end{minipage}

\caption{\label{fig:TaylorGreen vorticity}z component of the vorticity at
$t=0$ (left) and $t=20$ (right) for the Taylor Green vortex}

\end{figure}

The flow conditions are $\rho_{0}=1$, $p_{0}=10{{}^2}$ to have an
initial Mach number everywhere lower than 0.082 and $\mu=1600$. The
computational domain is $\left[-\pi,\pi\right]{{}^3}$ and a $128{{}^3}$
Cartesian grid was used. For this case, it is generally admitted that
mesh convergence occurs around a $256{{}^3}$ grid for most numerical
methods (See \citep{key-30,key-32}). Figure \ref{fig:TaylorGreen vorticity}
shows the z component of the vorticity at $t=0$ and $t=20$.

\begin{figure}[H]
\begin{minipage}[t]{0.45\textwidth}%
\includegraphics[width=1\textwidth,bb=0bp 200bp 595bp 600bp,clip]{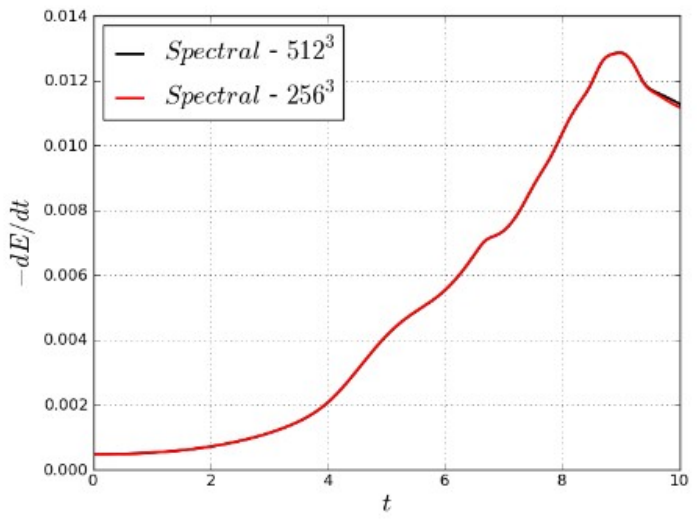}%
\end{minipage}\ %
\begin{minipage}[t]{0.45\textwidth}%
\includegraphics[width=1\textwidth,bb=0bp 200bp 595bp 600bp,clip]{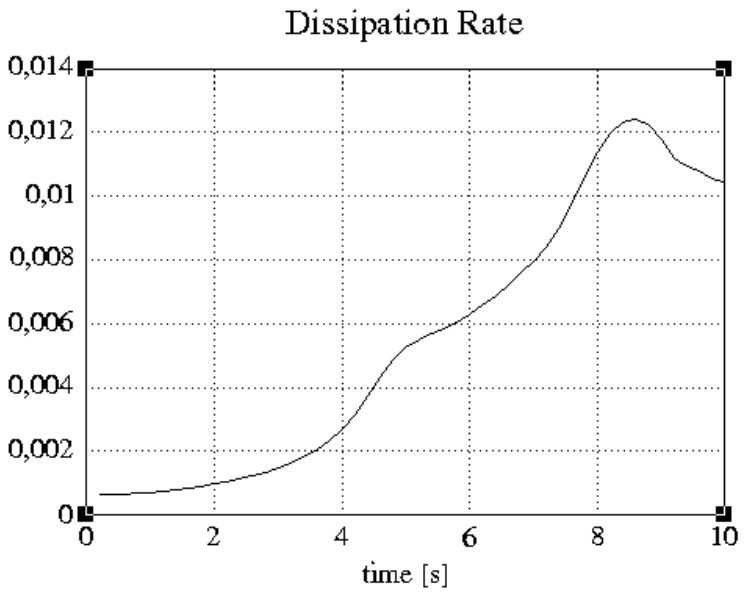}%
\end{minipage}

\caption{dissipation rate vs time for the reference solution taken from \citep{key-30}
(left) and computed with M4 scheme (right)}
\end{figure}
\begin{figure}[H]
\centering\includegraphics[width=0.9\textwidth,bb=0bp 200bp 595bp 600bp,clip]{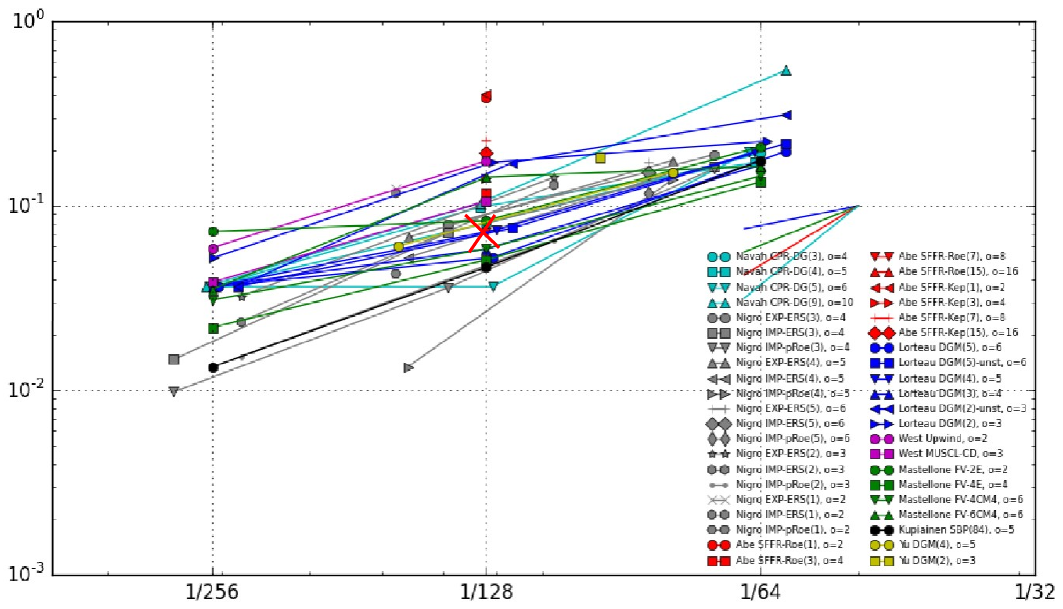}

\caption{\label{fig:TG results comparaison}Comparison with other high order
method results taken from \citep{key-30}, M4 results are marked with
a red cross}

\end{figure}

The precision of the results are evaluated using the following relative
error:

\begin{equation}
\Delta\epsilon_{1}=\frac{\left\Vert \frac{dE_{k}}{dt}-\frac{dE^{ref}_{k}}{dt}\right\Vert _{t,\infty}}{\left\Vert \frac{dE^{ref}_{k}}{dt}\right\Vert _{t,\infty}}\label{eq:TaylorGreen relative error}
\end{equation}

with $E_{k}=\frac{1}{\rho_{0}}\intop_{\varOmega}\rho\frac{\vec{v}.\vec{v}}{2}d\varOmega$
the total kinetic energy in the computational domain and $\frac{dE^{ref}_{k}}{dt}$
the energy dissipation from the reference converged solution. The
normalization factor was not given in \citep{key-30} but confirmed
by the author in a private communication. A large number of computational
codes using high order methods were compared in \citep{key-30}. Results
are plotted on Figure \ref{fig:TG results comparaison}. With an approximate
relative error of 8\% the M4 scheme performs relatively well with
respect to all those methods. 

\subsection{3D Riemann problem}

\begin{figure}[H]
\begin{minipage}[t]{0.45\textwidth}%
\includegraphics[scale=0.25,bb=300bp 0bp 1500bp 1025bp,clip]{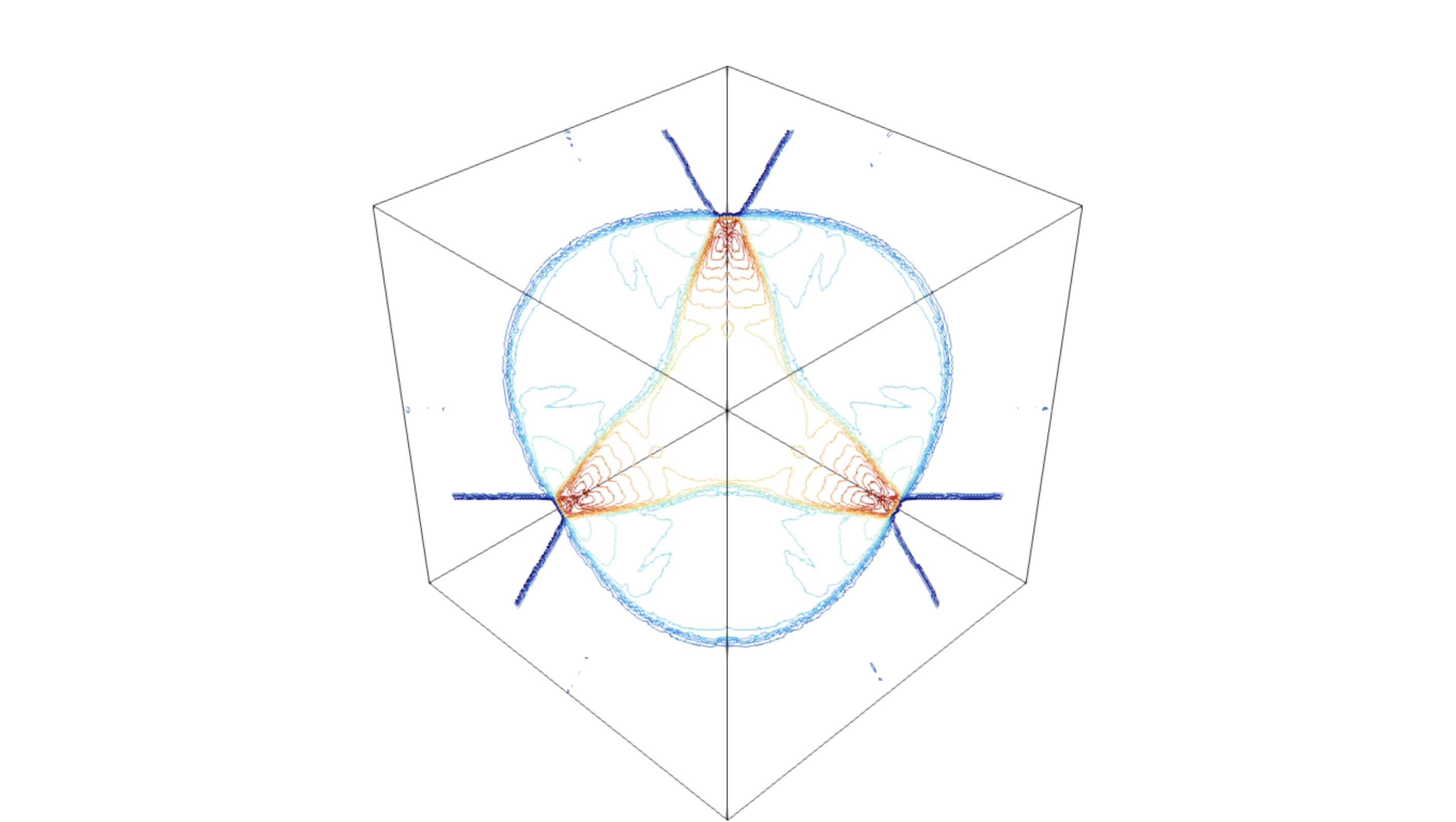}%
\end{minipage}\ %
\begin{minipage}[t]{0.45\textwidth}%
\includegraphics[scale=0.25,bb=300bp 0bp 1500bp 1025bp,clip]{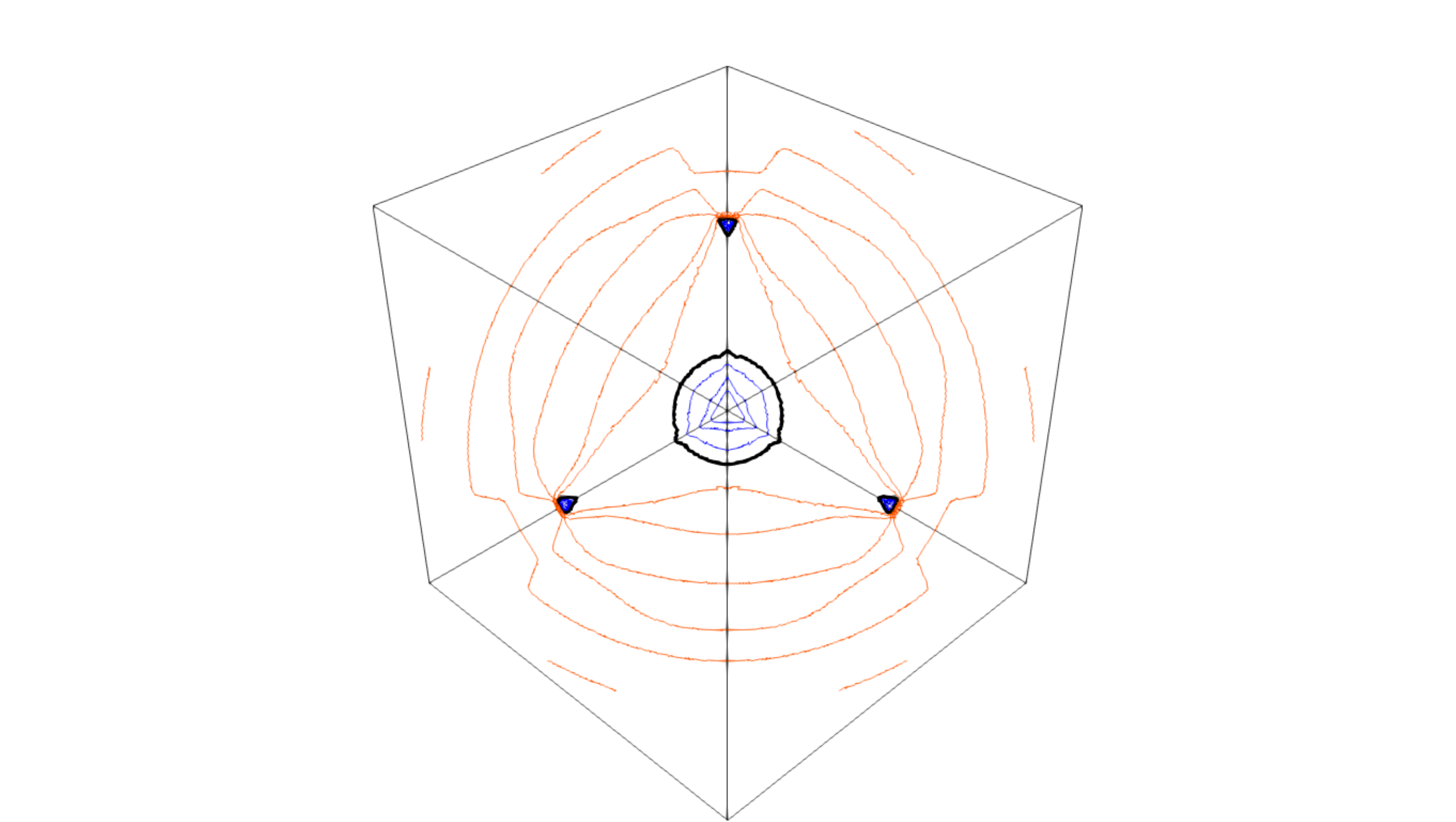}%
\end{minipage}

\caption{\label{fig:3D Riemann Left:-Density-contours}Left: Density contours
from 0.494650 to 3.041854 colored by pressure from 0.337496 (blue)
to 4.813974 (orange) Right: Self similar Mach (blue: 9 contours from
0.1 to 0.9, bold black: sonic contour, orange: 8 contours from 1.5
to 5.0)}

\end{figure}

Hoppe et al. have extended the classical 2D Riemann test cases in
3D. Reference calculations can be found in \citep{key-31}. A fifth
order WENO was used over a $1024{{}^3}$ uniform Cartesian mesh. Case
\#2 in the paper was computed with M432 scheme over a lower resolution
mesh ($200{{}^3}$ grid). The results are presented on Figure \ref{fig:3D Riemann Left:-Density-contours}.
With the 8 sectors of the cubic domain noted $x^{+/-}y^{+/-}z^{+/-}$
($+$ meaning upper half and $-$ lower half along the given direction
of the computational domain) the initial conditions are:

\begin{equation}
\begin{array}{lccccc}
 & p & \rho & u & v & w\\
x{{}^+}y{{}^+}z{{}^-} & 1.1 & 1.1 & 0.0 & 0.0 & 0.893871\\
x{{}^-}y{{}^+}z{{}^-} & 0.35 & 0.506475 & 0.893871 & 0.0 & 0.893871\\
x{{}^-}y{{}^-}z{{}^-} & 1.1 & 1.1 & 0.893871 & 0.893871 & 0.893871\\
x{{}^+}y{{}^-}z{{}^-} & 0.35 & 0.506475 & 0.0 & 0.893871 & 0.893871\\
x{{}^+}y{{}^+}z{{}^+} & 0.35 & 0.506475 & 0.0 & 0.0 & 0.0\\
x{{}^-}y{{}^+}z{{}^+} & 1.1 & 1.1 & 0.893871 & 0.0 & 0.0\\
x{{}^-}y{{}^-}z{{}^+} & 0.35 & 0.506475 & 0.893871 & 0.893871 & 0.0\\
x{{}^+}y{{}^-}z{{}^+} & 1.1 & 1.1 & 0.0 & 0.893871 & 0.0
\end{array}\label{eq:Rieman 3D init}
\end{equation}

\begin{figure}[H]
\includegraphics[width=1\textwidth,bb=0bp 250bp 595bp 550bp,clip]{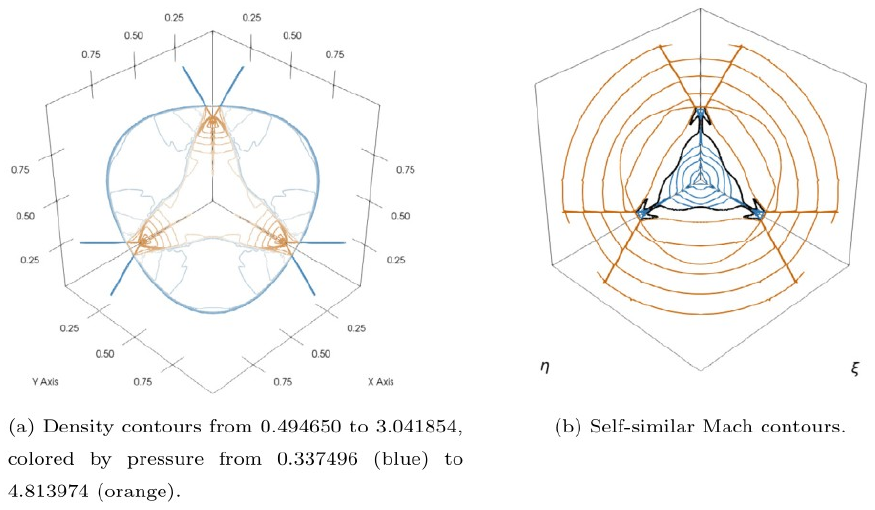}

\caption{\label{fig: 3D Riemann Reference-solution-taken}Reference solution
taken from \citep{key-31}}
\end{figure}

The solutions are compared at $t=0.2$ in a centered slice normal
to $\left(1,1,1\right)$, the reference solution is shown on Figure
\ref{fig: 3D Riemann Reference-solution-taken}. The left part of
the figures represents density contours colored by pressure. The agreement
between M432 and the reference solution is very good given the lower
resolution used with M432. On the right side of the Figures, self
similar Mach contours are shown. Given the transform: $\xi'=\frac{x-0.5}{t}$,
$\eta'=\frac{y-0.5}{t}$, $\zeta'=\frac{z-0.5}{t}$, the definition
of the self similar Mach considered is:

\begin{equation}
M_{a}=\sqrt{\frac{\left(u-\xi'\right){{}^2}+\left(v-\eta'\right){{}^2}+\left(w-\zeta\right){{}^2}}{\gamma RT}}\label{eq: self similar Mach}
\end{equation}

For the self similar Mach contours, the agreement is not as good.
But the main features like the localization of the subsonic zones
and the general shape of the high Mach contours are also caught by
the M432 calculation. It is not clear at this stage which part of
the difference comes from the scheme and which comes from the resolution
difference. But because this study has been carried out with very
limited compute resources, the resolution of the reference solution
is currently out of reach.

\section*{Conclusion}

In this paper, a new MUSCL scheme has been introduced. It is fourth
order accurate on unstructured meshes for smooth solutions. The switching
between a limited second order scheme and a third or fourth order
reconstruction occurs based on a simple smoothness indicator function
inspired by a well known artificial viscosity sensor. The scheme has
been successfully applied to the compressible Navier-Stokes equations.
When coupled with an appropriate Riemann solver, the scheme performs
well in both ends of the Mach regime. The switching or limiting procedure
is done wave by wave in the characteristic space. A simple numerical
tuning of the smoothness thresholds can be used widely and does not
need any problem dependent refinement. The perspectives opened by
this work are multiple. First, there is room for some improvements
in the method to make the switching function more selective especially
on coarse meshes. Second, the method seems to be extendable to orders
higher than four straightforwardly. Third, the face based polynomial
reconstruction procedure introduced in this paper could also be used
in WENO type schemes. Finally, the method could be applied to other
systems of conservation laws like for instance Shallow Waters problems
with dry fronts.

\section*{Acknowledgment}

The author would like to thank Prof. Koen Hillewaert from Liege University
for the fruitful discussion.


\begin{thebibliography}{99}
\bibitem{key-1}C. Le Touze, A. Murrone, H. Guillard: Multislope MUSCL
method for general unstructured meshes. Journal of Computational Physics
284 (2015) 389-41.

\bibitem{key-2}M. Cada, M. Torrilhon: Compact third-order limiter
functions for finite volume methods. Journal of Computational Physics
228 (2009) 4118-4145.

\bibitem{key-3}G. D. Van Albada, B. Van Leer, and WW Roberts Jr.
A comparative study of computational methods in cosmic gas dynamics.
Astronomy and Astrophysics, vol. 108, no. 1, Apr. 1982, p. 76-84.,
108:76\textendash 84, 1982

\bibitem{key-4}S. Simon, J.C. Mandal: A cure for numerical shock
instability in HLLC Riemann solver using antidiffusion control. Computers
\& Fluids Volume 174, 30 September 2018, Pages 144-166

\bibitem{key-5}E. F. Toro, M. Spruce, W. Speares: Restoration of
the contact surface in the HLL-Riemann Solver, Shock Waves 4 (1994)
25-34.

\bibitem{key-6}B. Einfeldt, On Godunov-type methods for gas dynamics,
SIAM Journal on Numerical Analysis 25 (2) (1988) 294-318.

\bibitem{key-7}J. Qiu, C.-W. Shu: On the construction, comparison,
and local characteristic decomposition for high-order central WENO
schemes. Journal of Computational Physics Volume 183, Issue 1, 20
November 2002, Pages 187-209.

\bibitem{key-8}G.-S. Jiang, C.-W. Shu: Efficient implementation of
weighted ENO schemes. Journal of Computational Physics Volume 126,
Issue 1, June 1996, Pages 202-228.

\bibitem{key-9}C. Shu, S. Osher: Efficient Implementation of Essentially
Non-oscillatory Shock-Capturing Schemes, II. Journal of Computational
Physics Volume 83, 1989, Pages 32-78.

\bibitem{key-10}R. Abgrall: On essentially non-oscillatory schemes
on unstructured meshes: analysis and implementation, Journal of Computational
Physics Volume 114 (1) (1994) 45-58

\bibitem{key-11}M. Dumbser, M. Käser: Arbitrary high order non-oscillatory
finite volume schemes on unstructured meshes for linear hyperbolic
systems, Journal of Computational Physics Volume 221 (2007) 693-723

\bibitem{key-12}P. Tsoutsanis, A. F. Antoniadis, D. Drikakis: WENO
schemes on arbitrary unstructured meshes for laminar, transitional
and turbulent flows, Journal of Computational Physics Volume 256 (2014)
254-276

\bibitem{key-13}P. Tsoutsanis: Stencil selection algorithms for WENO
schemes on unstructured meshes, Journal of Computational Physics Volume
475 (2023) 108840

\bibitem{key-14}A. Jameson, E. Turkel: Numerical Solution of the
Euler Equations by Finite Volume Methods Using Runge-Kutta Time Stepping
Schemes. AIAA Journal July 1981.

\bibitem{key-15}G. Gassner, F. Lorcher, C. Munz, A contribution to
the construction of diffusion fluxes for finite volume and discontinuous
Galerkin schemes, Journal of Computational Physics Volume 224 (2)
(2007) 1049\textendash 1063.

\bibitem{key-16}A. Rohde, Eigenvalues and Eigenvectors of the Euler
equations in general geometries, 15th AIAA Computational Fluid Dynamics
Conference, 11-14 June 2001 Anaheim, California

\bibitem{key-17}S. Dellacherie, J. Jung, P. Omnes, P-A. Raviart.
Construction of modified Godunov-type schemes accurate at any Mach
number for the compressible Euler system. Math Models Methods Appl
Sci. 2016;26(13):2525-2615

\bibitem{key-18}T. Unfer, Third order asynchronous time integration
for gas dynamics, Journal of Computational Physics Volume 440 (2021)
110434

\bibitem{key-19}N. Fleischmann, S. Adami, N. A. Adams. Numerical
symmetry-preserving techniques for low-dissipation shock-capturing
schemes. Computers and Fluids 189 (2019) 94-107

\bibitem{key-20}B. Van Leer, Towards the ultimate conservative difference
scheme V: a second\textendash order sequel to Godunov\textquoteright s
method, Journal of Computational Physics 32 (1979) 101\textendash 136

\bibitem{key-21}B. Koren, A robust upwind discretization method for
advection, diffusion and source terms, in: Koren Vreugdenhil (Ed.),
Numerical Methods for Advection\textendash Diffusion Problems, Vieweg,
Braunschweig, Germany, 1993, pp. 117\textendash 138

\bibitem{key-22}D. S. Balsara and Chi-Wang Shu, Monotonicity Preserving
Weighted Essentially Non-oscillatory Schemes with Increasingly High
Order of Accuracy, Journal of Computational Physics 160, 405-452 (2000)

\bibitem{key-23}P. Tsoutsanis, A. F. Antoniadis, K. W. Jenkins, Improvement
of the computational performance of a parallel unstructured WENO finite
volume CFD code for Implicit Large Eddy Simulation, Computers and
Fluids 173 (2018) 157\textendash 170

\bibitem{key-24}J. O. Langseth, R. J. LeVeque, A wave propagation
method for Three-Dimensional Hyperbolic Conservation Laws, Journal
of Computational Physics 165 (2000) 126-166

\bibitem{key-25}H. Nishikawa, On the loss and recovery of second-order
accuracy with U-MUSCL, Journal of Computational Physics 417 (2020)
109600

\bibitem{key-26}B. van Leer, H. Nishikawa, Towards the ultimate understanding
of MUSCL: Pitfalls in achieving third-order accuracy, Journal of Computational
Physics 446 (2021) 110640

\bibitem{key-27}E. Padway, H. Nishikawa, Resolving Confusions over
Third-Order Accuracy of Unstructured MUSCL, AIAA Journal Volume 60,
Number 3, March 2022

\bibitem{key-28}A. Jimenez-Garcia, G. N. Barakos, Assessment of a
high-order MUSCL method for rotor flows, International Journal for
Numerical Methods in Fluids, Volume 87, issue6, 30 June 2018 pages
292-327

\bibitem{key-29}H.Q. Yang, Z. J. Chen, A. Przekwas, J. Dudley, A
high-order CFD method using successive differentiation, Journal of
Computational Physics 281 (2015) 690-707

\bibitem{key-30}K. Hillewaert 4th International Workshop on High-Order
CFD Methods, BS1 - DNS of the transition of the Taylor-Green vortex,
Re=1600, https://how4.cenaero.be/sites/how4.cenaero.be/files/2025-01/BS1\_Summary\_Hillewaert.pdf

\bibitem{key-31}N. Hoppe, N. Fleischmann, B. Biller, S. Adami, N.
A. Adams, A systematic analysis of three-dimensional Riemann problems
for verification of compressible-flow solvers, Computers and Fluids
278 (2024) 106298

\bibitem{key-32}W. M. van Rees, A. Leonard, D.I. Pullin, P. Koumoutsakos,
A comparison of vortex and pseudo-spectral methods for the simulation
of a periodic vortical flows at high Reynolds numbers, Journal of
Computational Physics 230 (2011) 2794-2805

\bibitem{key-33}S. Tan, C.-W. Shu, Inverse Lax-Wendroff procedure
for numerical boundary conditions of conservation laws, Journal of
Computational Physics 229 (2010) 8144-8166

\bibitem{key-34}M. Ciallela, E. Gaburro, M. Lorini, M. Ricchiuto,
Shifted boundary polynomial corrections for compressible flows: high
order on curved domains using linear meshes, Applied Mathematics and
Computation, Volume 441, 15 March 2023, 127698

\bibitem{key-43}R. Costa, J. M. Nobrega, S. Clain, G. J. Machado,
Efficient very high-order accurate polyhedral mesh finite volume scheme
for 3D conjugate heat transfer problems in curved domains, Journal
of Computational Physics, Volume 445, 15 November 2021, 110604

\end{thebibliography}
\end{document}